\documentclass[10pt,letterpaper]{amsart}
\usepackage{amsmath,amssymb,amsthm}
\usepackage[expansion=false]{microtype}
\usepackage[letterpaper,hmargin=1.25in,vmargin=1in]{geometry}
\usepackage{xcolor}
\definecolor{ink}{rgb}{0.09,0.23,0.34}
\usepackage[colorlinks=true,allcolors=ink,bookmarksnumbered=true,
  pdfauthor={Leonardo F. Cavenaghi, Bogdan Georgiev, Xiaolong Li, Peter Petersen, and Llohann D. Speran\c{c}a}]{hyperref}
\hypersetup{pdftitle={Positive sectional curvature on S\unichar{8310} \texttimes{} S\unichar{8311} with a Riemannian submersion onto the round S\unichar{8310}}}
\allowdisplaybreaks[1]
\numberwithin{equation}{section}
\newtheorem{theorem}{Theorem}[section]
\newtheorem{corollary}[theorem]{Corollary}
\newtheorem{proposition}[theorem]{Proposition}
\newtheorem{lemma}[theorem]{Lemma}

\DeclareMathOperator{\Isom}{Isom}
\DeclareMathOperator{\Aut}{Aut}
\newcommand{\CP}{\mathbb{CP}}
\newcommand{\Z}{\mathbb Z}
\newcommand{\R}{\mathbb R}
\newcommand{\HH}{\mathbb H}
\newcommand{\OO}{\mathbb O}
\newcommand{\RP}{\mathbb{RP}}
\newcommand{\dd}{\mathrm d}
\newcommand{\ip}[2]{\langle #1,#2\rangle}
\newcommand{\eps}{\varepsilon}
\newcommand{\II}{\mathrm{II}}
\newcommand{\Id}{\mathrm{Id}}
\DeclareMathOperator{\Spin}{Spin}
\DeclareMathOperator{\SO}{SO}
\DeclareMathOperator{\SU}{SU}
\DeclareMathOperator{\Gr}{Gr}
\DeclareMathOperator{\Hess}{Hess}
\DeclareMathOperator{\tr}{tr}
\DeclareMathOperator{\Span}{span}
\DeclareMathOperator{\Ima}{Im}
\DeclareMathOperator{\Rea}{Re}

\newcommand{\area}{\operatorname{area}}
\newcommand{\arxiv}[1]{\href{https://arxiv.org/abs/#1}{arXiv:#1}}

\title[Positive curvature on $S^6\times S^7$]{Positive sectional curvature on $S^6\times S^7$\\
with a Riemannian submersion onto the round $S^6$}
\author[L.~F.~Cavenaghi]{Leonardo~F.~Cavenaghi}
\address{Institute of Mathematics and Informatics, Bulgarian Academy of Sciences}
\email{leonardofcavenaghi@gmail.com}
\thanks{Leonardo F. Cavenaghi is supported by the Simons Foundation (grant SFI-MPS-T-Institutes-00007697) and by the Ministry of Education and Science of the Republic of Bulgaria (grant DO1-239/10.12.2024).}

\author[B.~Georgiev]{Bogdan~Georgiev}
\email{bogdan.m.georgiev@gmail.com}

\author[X.~Li]{Xiaolong~Li}
\address{Department of Mathematics and Statistics, Auburn University, Auburn, AL 36849, USA}
\email{xil0005@auburn.edu}
\thanks{Xiaolong Li's research was supported in part by NSF grant DMS-2553660 and a start-up grant from Auburn University.}

\author[P.~Petersen]{\\Peter~Petersen}
\address{University of California, Los Angeles, 520 Portola Plaza, Los Angeles, CA 90095, USA}
\email{petersen@math.ucla.edu}

\author[L.~D.~Speran\c{c}a]{Llohann~D.~Speran\c{c}a}
\email{lsperanca@gmail.com}

\subjclass[2020]{Primary 53C20, Secondary 53C21}
\keywords{Positive sectional curvature, Riemannian submersion, product of spheres, Cheeger deformation}
\date{}

\begin{document}

\begin{abstract}
We construct positively curved metrics on $S^6\times S^7$ and $S^2\times S^3$ for which the first projection is a Riemannian submersion onto the unit round sphere. In both examples the fiber has dimension larger than the base. We determine the planes of least curvature and the isometry groups, and study holonomy. On $S^2\times S^2$ we prescribe both projections as Riemannian submersions onto the same nonround sphere, allowing also independent changes of the two base metrics. On the nontrivial $S^2$-bundle over a round $S^2$ we prove that a submersion metric cannot have positive sectional curvature, and construct one with positive second intermediate Ricci curvature.
\end{abstract}
\maketitle

\section{Introduction}

Let $F\hookrightarrow (M,g)\xrightarrow{\pi}(B,b)$ be a Riemannian submersion, where $M$ is closed and has positive sectional curvature. Suppose that both $F$ and $B$ have positive dimension. A conjecture attributed to Petersen and Wilhelm asserts that $\dim F<\dim B$ \cite{GR}. For totally geodesic fibers this follows at once from the Gray--O'Neill formula \cite{Gray,ON}. Indeed, with $A$ the integrability tensor and $X$ a unit horizontal vector, one has $\sec(X,V)=|A_X^*V|^2$ for every unit vertical vector $V$. Hence $A_X^*$ embeds the vertical space into the orthogonal complement of $X$ in the horizontal space.

Cavenaghi, Georgiev and Speran\c{c}a \cite{CGS} and Li and Petersen \cite{LP2} obtained $\dim F=\dim B$ for the first projection of $S^2\times S^2$. Li and Petersen \cite{LP7} also obtained equality on $S^7\times S^7$ and, by restriction, on $S^3\times S^3$. Can the fiber have dimension larger than that of the base?

For the first projection of $S^2\times S^3$ we obtain $\dim F=3>2=\dim B$. Dimension five is the lowest possible, since a closed positively curved manifold cannot fiber over a circle. In a concurrent preprint Jiang \cite[Corollary~1.2]{Jiang} obtains the same inequality with positive Gaussian curvature on the base. In Corollary~\ref{cor:quaternion} we prescribe the unit round base by restriction from $S^6\times S^7$.

We denote by $\OO$ the octonions and consider the diagonal action of $G_2=\Aut(\OO)$ on the unit spheres $S^6\subset\Ima\OO$ and $S^7\subset\OO$. Write $\pi_1,\pi_2$ for the projections. Given a metric $g$, its \emph{cometric} is the bilinear form $g^*$ on the cotangent bundle defined by $g^*(\xi,\eta)=g(\xi^{\sharp_g},\eta^{\sharp_g})$, where $g(\xi^{\sharp_g},\cdot)=\xi$. We use the same notation for the associated quadratic form.

\begin{theorem}\label{th:main}
There is a real-analytic family of $G_2$-invariant metrics $g_r$ on $S^6\times S^7$ for which $\pi_1$ is a Riemannian submersion onto the unit round $S^6$. The cometric $g_r^*$ is affine in $r$. The metric $g_0$ has nonnegative sectional curvature and $g_r$ has positive sectional curvature for all sufficiently small nonzero $r$. Moreover,
\begin{equation}\label{eq:bound}
 \min\sec_{g_r}=\kappa r^2+O(r^4),\qquad 4.68152<10^9\kappa<4.68156.
\end{equation}
\end{theorem}

\begin{corollary}\label{cor:quaternion}
For every quaternion subalgebra $\HH\subset\OO$, the product $S^2\times S^3\subset\Ima\HH\times\HH$ of the unit spheres is totally geodesic. The induced metric $g_r^{\HH}$ has cometric affine in $r$ and makes $\pi_1$ a Riemannian submersion onto the unit round $S^2$. For all sufficiently small nonzero $r$ we have $\min\sec_{g_r^{\HH}}=\min\sec_{g_r}>0$. The metric and the submersion descend to $S^2\times\RP^3$.
\end{corollary}

These projections are the bundle maps of the trivial principal $S^3$- and $\SO(3)$-bundles. Prescribing the bundle map as a Riemannian submersion does not require an isometric principal action. In fact no free circle acts isometrically on our examples. For Jiang's metric \cite[Theorem~1.1]{Jiang} the right action of $\mathrm{Sp}(1)$ on the second factor is free and isometric. The diagonal conjugation action in Theorem~\ref{th:isom} has singular orbits, for instance $S^2\times\{1\}$. In \cite{GFL,Ott} the same $S^2\times S^3$ occurs as a circle bundle over $S^2\times S^2$.

We identify $S^6\times S^7$ with $V_2(\R^8)$ by $(p,x)\mapsto(x,px)$. On this Stiefel manifold we give slightly different weights to the two columns and perform Cheeger deformations by $\Spin(7)$ and $G_2$, in this order. Up to homothety this gives $g_0$. Three families of flat planes remain. Two are tangent to tori in the quaternionic products, where a deformation of the cometric suffices. For the third we use the octonionic associator, which vanishes on every quaternion subalgebra.

Following Brendle and Hung \cite{BH}, we minimize sectional curvature on disks transverse to the flat families, allowing both the point and the plane to move. For the first two families reflection in a quaternion subalgebra reduces the calculation to a single angle on $S^2\times S^3$. For the third, a Lie bracket gives a strictly larger lower bound.

\begin{theorem}\label{th:orbits}
For all sufficiently small nonzero $r$, the planes of least sectional curvature of $g_r$ form two $G_2$-orbits. Each is a Morse--Bott critical submanifold of the sectional curvature function, diffeomorphic to $V_2(\R^7)=G_2/\SU(2)$. The footpoint projection maps them diffeomorphically onto the two sets
\[
 \big\{(p,x)\in S^6\times S^7:(\Rea x,\ip{p}{x})=\pm(a(r),b(r))\big\},
\]
one for each sign. Near zero the functions $a>0$ and $b$ are real analytic, respectively even and odd, with $0.22346<a(0)^2<0.22347$. At each such point the plane of least curvature is tangent to the product determined by the quaternion subalgebra generated by $p$ and $\Ima x$.
\end{theorem}

Liu and Xu \cite{LX67} also obtained positive curvature on $S^6\times S^7$ by deforming with respect to $\Spin(7)$ and $G_2$. They shorten the frame circle and are left with two families of flats. We show in Section~\ref{sec:comparison} that for their metrics $g_\epsilon+s(h+\lambda k)$, with $\epsilon,\lambda>0$ fixed and $s\ne0$ sufficiently small, the map $F(x,y)=y\bar x$ fails to be a Riemannian submersion for any metric on $S^6$. In the first family of \cite{LP7} and in \cite{LX66} all minimizing planes lie in a fixed $S^3\times S^3$. In Theorem~\ref{th:orbits} the quaternion subalgebra varies with the footpoint.

Can we obtain further examples by taking Hopf quotients of the second factors? We first consider isometric actions.

\begin{theorem}\label{th:isom}
For any positively curved metric on $S^2\times S^3$ invariant under diagonal quaternionic conjugation, the identity component of the isometry group is the diagonal $\SO(3)$. Likewise, for any positively curved metric on $S^6\times S^7$ invariant under the diagonal $G_2$-action, the identity component is $G_2$. In either case every Killing field has a zero. For the metrics of Theorem~\ref{th:main} and Corollary~\ref{cor:quaternion}, with $r\ne0$ sufficiently small, the full groups are
\[
 \Isom(g_r)=G_2,\qquad
 \Isom(g_r^{\HH})=\SO(3)\times\langle(p,x)\mapsto(p,-x)\rangle .
\]
\end{theorem}

If we only require the orbit map to be a Riemannian submersion, quotients within the fibers lead us to consider the holonomy of $\pi_1$.

\begin{theorem}\label{th:factor}
At $r=0$ the holonomy groups of the first projections on $S^2\times S^3$ and $S^6\times S^7$ are $\SO(4)$ and $\Spin(7)$, respectively. For small nonzero $r$ the holonomy on $S^3$ consists of the maps $x\mapsto Ax/|Ax|$, $A\in\mathrm{SL}(4,\R)$, and that on $S^7$ contains smooth families of arbitrarily large dimension. For these nonzero parameters the differentials of the holonomy maps are unbounded on both fibers.

For $n=2,6$ there is a $C^\infty$ neighborhood of the initial metric on $S^n\times S^{n+1}$, among metrics making $\pi_1$ a Riemannian submersion, in which $\pi_1$ admits no factorization by Riemannian submersions through a manifold of dimension $d$ with $n<d<2n+1$.
\end{theorem}

For Jiang's metric the circle of right multiplications by $e^{it}$ gives such a factorization,
\[
 S^2\times S^3\longrightarrow S^2\times S^2\longrightarrow S^2,\qquad
 (p,x)\longmapsto(p,xi\bar x)\longmapsto p .
\]
Give $S^2\times S^2$ the quotient metric. Since the first map and the composite are Riemannian submersions, so is the second by \eqref{pull}. For our metrics even the first map is excluded by Proposition~\ref{prop:hopf}.

For earlier results on these manifolds we refer to Wilking \cite{Wilking02,Wilking}, whose almost positively curved metric lifts to $V_2(\R^8)$, and to DeVito, Dom\'inguez-V\'azquez, Gonz\'alez-\'Alvaro and Rodr\'iguez-V\'azquez \cite{DDGR}, who obtained positive second intermediate Ricci curvature on $S^6\times S^7$ with a totally geodesic $S^2\times S^3$. Kerin \cite{Kerin} obtained $\dim F>\dim B$ with almost positive sectional curvature on nontrivial $S^7$-bundles.

\subsection{The four-dimensional case}

Suppose that $M^4$ is simply connected and that the fibers are connected. As observed in \cite[Introduction]{CGS}, $\pi$ is an $S^2$-bundle over $S^2$. Indeed $\chi(M)=2+b_2(M)>0$ excludes odd-dimensional bases by multiplicativity. The base is simply connected, hence a two-sphere. The fiber is orientable and its fundamental group is a quotient of $\pi_2(S^2)$, so it too is a two-sphere. By Smale's theorem \cite{Smale} the bundles are classified by $\pi_1(\SO(3))=\Z/2$.

Both $S^2$-bundles over $S^2$ are circle quotients of $S^2\times S^3$. Can we then use Corollary~\ref{cor:quaternion} to obtain positive curvature on $\CP^2\#\overline{\CP}^{\,2}$? The orbit maps considered in Section~\ref{sec:hopf} fail to be Riemannian submersions for our metrics. For the nontrivial bundle we have the following restriction on \emph{any} submersion metric.

\begin{theorem}\label{th:twisted}
Let $\pi\colon(E,g)\to S^2$ be a Riemannian submersion of the nontrivial $S^2$-bundle onto a round sphere. Let $L$ be the length of a great circle. If $\sec_g\ge0$, there are at least two geometrically distinct closed horizontal lifts of great circles. Each has a unit speed parametrization $c\colon\R\to E$ of period $L$ along which there is a parallel vertical unit field $V$ with $V(t+L)=-V(t)$. The parallel line $\R V$ and the flat plane $\Span\{\dot c,V\}$ descend to the closed curve. In particular $g$ cannot have positive sectional curvature.
\end{theorem}

It remains to decide whether the nontrivial bundle admits a positively curved submersion metric over a nonround sphere. The proof uses the odd Euler number of the vertical bundle along a section. For the trivial bundle this number is even.

Recall that a metric has positive second intermediate Ricci curvature if $\sec(U,V)+\sec(U,W)>0$ for every orthonormal triple $U,V,W$.

\begin{theorem}\label{th:ric2}
The nontrivial $S^2$-bundle $\CP^2\#\overline{\CP}^{\,2}\to S^2$ admits metrics of positive second intermediate Ricci curvature for which the bundle projection is a Riemannian submersion onto the unit round sphere.
\end{theorem}

We use the quotient of $S^2\times S^3$ by the Hopf circle on $S^3$, acting with weight three on $S^2$. This choice allows us to change the connection by means of a linear coordinate on $S^3$ before shrinking the fibers.

\subsection{The two projections on \texorpdfstring{$S^2\times S^2$}{the product of two-spheres}}

Going back to \cite{CGS,LP2}, can we also prescribe the second projection? Given metrics $b_1,b_2$ on the two spheres, we need only require $h^*(\xi,0)=b_1^*(\xi)$ and $h^*(0,\eta)=b_2^*(\eta)$, leaving the mixed pairing $h^*((\xi,0),(0,\eta))$ free. We identify covectors with vectors by the unit round metric.

\begin{theorem}\label{thm}
There are real-analytic families of metrics $b_s$ on $S^2$ and $h_{s,t,\eps}$ on $S^2\times S^2$ for which both projections onto $(S^2,b_s)$ are Riemannian submersions. The metric $b_0$ is round of curvature two and $b_s$ is nonround for small $s\ne0$. The cometric of $h_{s,t,\eps}$ is quadratic in $t$. At $t=0$ the metric is independent of $\eps$, has nonnegative sectional curvature and has a flat plane at every point. For some $\eps_0>0$ and $0<|t|\le s\le\eps\le\eps_0$ we have
\begin{equation}\label{fixedbase}
 \min\sec_{h_{s,t,\eps}}=s^2t^2\left(\frac{\eps}{3}+O(\eps^2)\right)
 \ge \frac{\eps s^2t^2}{4},
\end{equation}
uniformly in $s,t$.

More generally, given symmetric $3\times3$ matrices $A_1,A_2$, one may change only the coefficient of $t^2$ in the cometric so that the $i$th projection has base cometric
\begin{equation}\label{eq:prescribe}
 b_s^*(v)+\eps t^2\ip{A_i(p\times v)}{p\times v},\qquad v\in T_p^*S^2 .
\end{equation}
The same estimate holds uniformly for $A_1,A_2$ in bounded sets, after decreasing $\eps_0$ if necessary. In both cases the first antipodal map is an isometry. The metrics and both submersions descend to $\RP^2\times S^2$, with the induced metric on the first base $\RP^2$.
\end{theorem}

With $A_1=A_2=0$ the bases stay fixed as $t$ varies. Allowing $A_1,A_2$ to vary gives six independent directions on each base, since $p\times v$ ranges over $\R^3$. We may, for instance, keep the first base fixed and decrease the area of the second. These variations are of order $\eps t^2$, whereas openness applied to \eqref{fixedbase} allows arbitrary $C^2$ changes of order $\eps s^2t^2$.

Liu, Liu and Zhang \cite{LLZ} independently obtained both submersions on $\RP^2\times S^2$ and its double cover. For $A_1=A_2=0$ our cometric and $\tfrac12 Q_{-s,-t}$ of \cite[(2.2)]{LLZ} agree to first order in $t$. Our choice of the quadratic term gives \eqref{fixedbase} up to $|t|=s$, including the independent variations in \eqref{eq:prescribe}. We compare the two variations in Section~\ref{sec:both}.

For the first projection of $S^2\times S^2$, Li and Petersen \cite[Corollary~7.1]{LP2} proved $C^2$-openness of the set of realizable base metrics. On $\RP^2\times S^2$, Liu, Liu and Zhang \cite[Corollary~2.4]{LLZ} realized each nearby pair of base metrics by a path of positively curved metrics representing uncountably many classes up to diffeomorphism and scale.

Even when the two bases agree, the submersions are distinguished by their holonomy.

\begin{corollary}\label{cor:twohol}
For the positively curved metrics on $S^2\times S^2$ of Theorem~\ref{thm}, the holonomy group of the second projection is $\SO(3)$. The holonomy group of the first projection contains smooth families of arbitrarily large dimension and has unbounded differentials.
\end{corollary}

\begin{corollary}\label{cor:fibers}
For small parameters the mean curvature vector of every fiber in Theorem~\ref{th:main}, Corollary~\ref{cor:quaternion} and Theorem~\ref{thm}, including their quotients, vanishes at some points and is nonzero at others. In dimensions five and thirteen the fibers of each submersion are mutually congruent.
\end{corollary}

\section{The metric on \texorpdfstring{$S^6\times S^7$}{S6 x S7}}\label{sec:metric}

Recall that a submersion $\pi\colon(M,g)\to(B,b)$ is Riemannian if and only if
\begin{equation}\label{pull}
                 g^*(\pi^*\xi,\pi^*\eta)=b^*(\xi,\eta)\circ\pi
\end{equation}
for all one-forms $\xi,\eta$ on $B$. Indeed, the image of $\dd\pi^*$ is the annihilator of $\ker\dd\pi$, whose metric dual is the horizontal space. In particular, prescribing the base metric is a linear condition on $g^*$. We use this observation throughout.

\subsection{The deformation}

We use the unit round metrics to write a covector at $(p,x)$ as $v=(v_1,v_2)$, with $v_1\perp p$ in $\Ima\OO$ and $v_2\perp x$ in $\OO$. Our convention for the octonions is
\[
 (a+b\ell)(c+d\ell)=(ac-\bar d b)+(da+b\bar c)\ell,\qquad a,b,c,d\in\HH.
\]
Any two octonions are contained in a quaternion subalgebra. An orthonormal pair $i,j$ in $\Ima\OO$ generates such an algebra and extends to a Cayley basis by choosing a unit $\ell$ perpendicular to it. In particular $G_2$ acts transitively on orthonormal pairs \cite[\S4.1]{Baez}.

Put $C(u\wedge w)=u\times w=\Ima(uw)$ for $u,w\in\Ima\OO$ and set
\[
 \delta=2^{-12},\quad h=\ip{px}{v_2},\quad
 Z=p\wedge v_1+\Ima x\wedge\Ima v_2,\quad a=\Rea x,\quad \rho=\ip p x .
\]
Here and below $u\wedge w$ acts by $y\mapsto\ip u y w-\ip w y u$, and we give the skew endomorphisms the inner product $-\frac12\tr(AB)$. We shall prove in Section~\ref{sec:g2} that the successive Cheeger deformations by $\Spin(7)$ and $G_2$ give the cometrics
\begin{align}
 q_{\rm hom}(v)&=4|v_1|^2+(2+2\delta)|v_2|^2+(38-2\delta)h^2
            +2(2+\delta)\ip{p(v_1x)}{v_2},\label{eq:homogeneous}\\
 q_0(v)&=q_{\rm hom}(v)+6|Z|^2-2|CZ|^2.\label{eq:q0}
\end{align}
The last two terms equal $6|\operatorname{proj}_{\mathfrak g_2}Z|^2$. Indeed, $C^*y$ acts by $z\mapsto y\times z$ and for a unit $y$ restricts to a complex structure on $y^\perp$. Thus $CC^*=3\Id$. The equivariant map $C$ vanishes on the irreducible adjoint module $\mathfrak g_2$, which has dimension $14=\dim\ker C$.

To deform $q_0$ we use two quadratic forms. Writing $b=\Rea v_2$ and $[p,x,v_1]=(px)v_1-p(xv_1)=p(v_1x)-(pv_1)x$, let
\begin{align}
 B_{\HH}(v)&=2(1+\delta^2)\big(b\ip{v_1}{x}+\rho\ip{pv_1}{v_2}\big)\notag\\
 &\qquad +(1+\delta)a\rho|v_2|^2-(1-\delta)b\ip{p}{v_2}+2abh,\label{eq:BH}\\
 B_*(v)&=\tfrac12\rho\ip{[p,x,v_1]}{v_2}.\label{eq:parts}
\end{align}
The subscript in $B_{\HH}$ indicates the term which survives on quaternion subalgebras. Neither form involves a choice of $\HH$. The desired metric is given by
\begin{equation}\label{eq:metric}
       8g_r^*=q_r=q_0+r\big(B_{\HH}+2(1+\delta^2)B_*\big).
\end{equation}
By Cauchy--Schwarz, $q_0(v)\ge q_{\rm hom}(v)\ge |v|^2/2$ and the absolute value of the coefficient of $r$ is bounded by $6(1+\delta^2)|v_1||v_2|+4|v_2|^2\le8|v|^2$. Hence $g_r$ is well defined and real analytic for $|r|\le1/32$. Every term is $G_2$-invariant. Changing $p$ to $-p$ pulls $g_r$ back to $g_{-r}$. Finally,
\[
 q_r(v_1,0)=4|v_1|^2+6|p\wedge v_1|^2-2|p\times v_1|^2=8|v_1|^2.
\]
This explains the factor $8$ in \eqref{eq:metric} and proves the submersion assertion by \eqref{pull}.

For a quaternion subalgebra $\HH$ the automorphism $a+b\ell\mapsto a-b\ell$ fixes precisely the corresponding $S^2\times S^3$. Thus the product is totally geodesic. Since the conormal space is the negative eigenspace, the cometric of the induced metric is obtained here by restricting $g_r^*$ to the fixed covectors. Taking $p,x,v_1,v_2\in\HH$ in \eqref{eq:metric} gives $B_*=0$ and the isometry $(p,x)\mapsto(p,-x)$. Writing $v_2=Hx$, $H\in\Ima\HH$, we have
\begin{align}
 q_0(v)&=4|v_1|^2+2(2+\delta)\ip{p\times v_1}{H}+(2+2\delta)|H|^2
 +(38-2\delta)\ip p H^2\notag\\
 &\qquad +4\left|p\times v_1+\tfrac12(H-\bar x Hx)\right|^2.\label{eq:slice}
\end{align}
Indeed, the cross product is an isometry from $\Lambda^2\Ima\HH$ to $\Ima\HH$ and $\Ima x\times\Ima v_2=(H-\bar xHx)/2$.

\subsection{Minimizing the sectional curvature}\label{sec:minimize}

On $\Gr_2(T^*M)$ we assign to $\Span\{\xi,\eta\}$ the sectional curvature of $U=\xi^{\sharp_g}$, $V=\eta^{\sharp_g}$. Thus $\sec_g=N_g/D_g$, where
\[
 N_g=\ip{R_g(U,V)V}{U}_g,\quad D_g=|U\wedge V|_g^2,\quad
 R_g(U,V)=[\nabla_U,\nabla_V]-\nabla_{[U,V]} .
\]

\begin{lemma}\label{lem:reduce}
Consider a smooth family of metrics on a closed manifold starting at a nonnegatively curved metric. Suppose the zero set of sectional curvature is a finite disjoint union of compact submanifolds with positive definite normal Hessian. For small parameters the minimum on each sufficiently small fixed normal disk is unique and depends smoothly, in location and value, on its center and the parameters. Every global minimum occurs in this way.

For a path $g_r$ write $N_{g_r}=N_0+rN_1+r^2N_2+O(r^3)$ in a smooth local frame. If $N_1$ vanishes along a component of the zero set, the coefficient of $r^2$ in the minimum on the disk centered at $\sigma$ in that component is
\begin{equation}\label{eq:min}
  \frac{1}{D_{g_0}(\sigma)}\min_z
  \left\{N_2(\sigma)+\dd N_1(z)+\tfrac12\dd^2N_0(z,z)\right\}.
\end{equation}
Here $z$ varies in the tangent space of the Grassmann bundle at $\sigma$, or in any affine translate of a complement to the tangent space of the zero set.
\end{lemma}

\begin{proof}
In normal coordinates the restriction of sectional curvature to each disk remains strictly convex, uniformly by compactness. The implicit function theorem gives the critical point in its interior. Off the tubular neighborhood the curvature stays bounded away from zero. Along a curve of velocity $z$ the expression in braces is the quadratic coefficient of the numerator, since $\dd N_0=0$. Only the initial area enters the quotient. The curve of critical points realizes the least such coefficient on the disk. Adding a velocity tangent to the zero set changes neither term involving $z$, which proves the last assertion.
\end{proof}

For analytic data the dependence is analytic. On products of spheres our auxiliary metric on the Grassmann bundle comes from recording the point and the round orthogonal projection onto the covector plane. Thus an orthogonal symmetry fixing the center preserves the disk and fixes its unique minimizer. If an involution fixes the initial plane pointwise, the same holds for the minimizing plane by continuity of the eigenspace dimensions. In \eqref{eq:min} one may equivalently average $z$ under the involution by convexity.

\subsection{The projection for the metrics of Liu and Xu}\label{sec:comparison}

We use \eqref{pull} to compare the two constructions on $V_2(\R^8)$. In frame coordinates our first projection is $F(x,y)=y\bar x$. Consider the metrics $g_\epsilon+s(h+\lambda k)$ of \cite[(1.1)]{LX67}, with $\epsilon,\lambda>0$ fixed.

At $s=0$ the frame-circle term in \cite[(2.3)]{LX67} vanishes on pullbacks, since $F$ is constant on the frame circles. The first two terms are $\Spin(7)$-invariant and hence constant on pullbacks of unit round covectors. Indeed the stabilizer $\Spin(6)$ of $i$ is transitive on $F^{-1}(i)$ and the stabilizer $\SU(3)$ of $(1,i)$ is transitive on the unit round covectors at $i$, as in Section~\ref{sec:g2}. The $G_2$ momentum of a pullback depends only on the base covector by equivariance of $F$. By $G_2$ symmetry it therefore suffices to evaluate the cometric at $(1,i)$ on the pullback of the unit round covector $j$ at $i$.

Write $L_z$ for left multiplication by $z$. At $(1,i)$ we have $\dd F(U,V)=V-iU$, so $F^*j$ is represented by $(ij,j)$ with momentum $M=1\wedge ij+i\wedge j$. The projections in \cite[(2.2)--(2.3)]{LX67} are $\Pi_sM=M-\frac12L_{ij}$ and $\Pi_gM=i\wedge j-\frac13 C^*(ij)$, where $C^*(ij)$ acts by zero on $1$. Thus the $g_\epsilon$-dual of $F^*j$ is
\[
       (M+2\Pi_sM+6\Pi_gM)(1,i)=(2ij,6j).
\]
The three contributions to the squared length of $F^*j$ are $2+2+4=8$. Thus $F$ is a Riemannian submersion for $g_\epsilon$ onto $S^6$ with the unit round metric divided by eight.

The frame rotation $(x,y)\mapsto(-y,x)$ preserves $F$ and $g_\epsilon$, so the dual at $(-i,1)$ is $(-6j,2ij)$. On these vectors \cite[(4.1)]{LX67} gives $h=0$ and $k(U,V)=|U|^2-|V|^2$, with values $-32$ and $32$. The derivative of the cometric on a covector is the negative of the metric variation on its dual. Hence the squared lengths of $F^*j$ are $8+32\lambda s+O(s^2)$ and $8-32\lambda s+O(s^2)$. Their difference is $64\lambda s+O(s^2)$, so for all sufficiently small $s\ne0$ no metric on the base makes this particular $F$ a Riemannian submersion.

\section{The flat planes of \texorpdfstring{$g_0$}{g0}}\label{sec:g2}

For a two-plane $P\subset\Ima\OO$ let $S(P)$ be its unit circle and let $k=ij$ for an orthonormal basis $i,j$ of $P$. Reversing the orientation changes only the sign of $k$.

\begin{proposition}\label{prop:flats}
The metric $g_0$ has nonnegative sectional curvature. Its flat planes form three compact connected submanifolds of $\Gr_2(T^*(S^6\times S^7))$ with positive definite normal Hessian. Two of them consist of the planes dual to the tangent planes of the totally geodesic flat tori
\[
 \mathcal A:\quad S(P)\times S(P),\qquad
 \mathcal B:\quad S(P)\times S(\R1+\R k).
\]
Each has dimension twelve. The third is a single fourteen-dimensional $G_2$-orbit, which we denote by $\mathcal C$.
\end{proposition}

\subsection{Cheeger deformation}

Suppose a compact group $G$ with bi-invariant metric $Q$ acts isometrically on $(M,g)$. The momentum of $\xi\in T_y^*M$ is the element $M_\xi\in\mathfrak g$ given by $Q(M_\xi,Z)=\xi(Z_y^\#)$, where $Z^\#$ is the action field of $Z$. For the submersion
\[
         (G,\lambda^{-1}Q)\times(M,g)\longrightarrow M,\qquad (a,y)\longmapsto ay,
\]
the dual of the pullback of $\xi$ at $(1,y)$ is $(\lambda M_\xi,\xi^{\sharp_g})$. Hence the Cheeger deformation at time $\lambda>0$ adds $\lambda|M_\xi|_Q^2$ to the cometric \cite{Cheeger,Muter,Ziller}. Keeping the covectors $\xi,\eta$ fixed, the Gray--O'Neill formula gives
\begin{equation}\label{eq:cheeger}
       N_{\rm new}\ge N_{\rm old}+\frac{\lambda^3}{4}|[M_\xi,M_\eta]|_Q^2 .
\end{equation}
Thus a flat after deformation comes from an old flat with commuting momenta, provided $N_{\rm old}\ge0$. The nonnegative difference in \eqref{eq:cheeger} has a minimum there. Hence any null vector of the new Hessian also lies in the kernel of the old Hessian and kills the differential of the bracket.

\subsection{The two columns}

Under the identification $(p,x)\mapsto(x,px)$ the inverse map is $(x,y)\mapsto(y\bar x,x)$. Write a velocity at the frame $(1,i)$ as $(b+ti,c-t)$, where $b,c\in\{1,i\}^\perp$. We start with the $\SO(8)$-invariant metric of squared length
\begin{equation}\label{eq:weights}
 \alpha|b|^2+\beta|c|^2+\gamma t^2,\qquad
 (\alpha^{-1},\beta^{-1},\gamma^{-1})=(2-\delta,2-3\delta,40-3\delta).
\end{equation}

\begin{lemma}\label{lem:columns}
This $\SO(8)$-invariant metric has nonnegative sectional curvature. Its flat tangent planes at $(1,i)$ have a basis $(b,0),(0,c)$ with $b,c$ orthonormal in $\{1,i\}^\perp$. The curvature Hessian is positive definite transversely to this family.
\end{lemma}

We use $\alpha\ne\beta$ in the proof in Appendix~\ref{app:columns}.

\subsection{The action of \texorpdfstring{$\Spin(7)$}{Spin(7)}}

For imaginary $p,q$ we have $L_pL_q+L_qL_p=-2\ip p q\Id$. The spin representation on $\OO$ satisfies $gL_pg^{-1}=L_{\varpi(g)p}$, where $\varpi$ is the vector representation of $\Spin(7)$. Thus $g$ acts on the product by $(p,x)\mapsto(\varpi(g)p,gx)$ and on frames by acting on both columns. The stabilizer $\Spin(6)$ of $i$ preserves the complex structure $L_i$ and has complex determinant one by semisimplicity. By dimension its image is $\SU(4)$, acting transitively on $S^7$ with stabilizer $\SU(3)$. In particular the product is homogeneous under $\Spin(7)$.

We take $Q(U,V)=-\tfrac18\tr(UV)$ in the spin representation. For $w\in\{1,i\}^\perp$ put
\[
 D_w=L_iL_{-iw},\qquad Y_w=1\wedge w+i\wedge(iw),\qquad J_0=L_i-4(1\wedge i).
\]
These span the orthogonal complement of $\mathfrak{su}(3)$ in $\mathfrak{spin}(7)$. Indeed $D_w$ anticommutes with $L_i$, whereas $Y_w,J_0$ belong to $\mathfrak{su}(4)$ and are orthogonal to $\mathfrak{su}(3)$ and to each other. Their squared norms are $|w|^2,|w|^2/2,3$, respectively.

At $(p,x)=(i,1)$ set $z=v_2-hi$. The frame velocity $(b+ti,c-t)$ corresponds to $(c-ib,b+ti)$ on the product. Hence $v$ has components $(z+iv_1,v_1,h)$ in the $b,c,t$ coordinates. The fields of $D_w,Y_w$ at the frame are $(w,-iw),(w,iw)$ and $J_0$ rotates the frame with angular speed $-3$. Thus the cometric after deformation at time $\delta$ is
\begin{align*}
 &(2-\delta)|z+iv_1|^2+(2-3\delta)|v_1|^2+(40-3\delta)h^2\\
 &\qquad{}+\delta\big(|z+2iv_1|^2+2|z|^2+3h^2\big).
\end{align*}
Expanding gives \eqref{eq:homogeneous} at $(i,1)$ and hence everywhere by equivariance.

\begin{lemma}\label{lem:hom}
For the metric with cometric $q_{\rm hom}$ the flat tangent planes at $(i,1)$ are $\Span\{D_b^\#,Y_b^\#\}$, one for each line $[b]\in\RP^5$ in $\{1,i\}^\perp$. The curvature Hessian is positive definite in normal directions.
\end{lemma}

\begin{proof}
The momenta of the covectors dual in \eqref{eq:weights} to $(b,0),(0,c)$ of Lemma~\ref{lem:columns} are
\[
        \alpha(D_b+2Y_b),\qquad \beta(D_w-2Y_w),\qquad w=ic .
\]
For the algebra $\HH$ generated by $i,b$, the multiplication rule gives
\[
 \begin{array}{c|cc}
       &\HH&\HH^\perp\\ \hline
 D_b   & y\mapsto by & y\mapsto-by\\
 Y_b   & y\mapsto yb & 0 .
 \end{array}
\]
In particular $D_b,Y_b$ commute. Since $w\perp ib$, write $w=t b+e$ with $e\perp\HH$. Applying the bracket to $1$ gives
\[
 [D_b+2Y_b,D_w-2Y_w]1=-D_b e-3D_e b=-2be .
\]
We used $D_e b=-eb$, obtained by interchanging $b,e$ in the table. Consequently the bracket vanishes precisely for $w=\pm b$. With $b$ fixed, $e$ gives local coordinates for $c$ near either solution. The differential $e\mapsto-2be$ is injective, giving the assertion on the Hessian by \eqref{eq:cheeger} once flatness is proved.

For $w=\pm b$ the momenta span $\mathfrak a=\Span\{D_b,Y_b\}$. The covector components on the fields $D_u^\#,Y_u^\#$ are $z+2iv_1,z$, whose half-sum and half-difference are $z+iv_1,iv_1$. Hence the displayed cometric pairs only components along the same real line in $\{1,i\}^\perp$. Our plane is therefore dual to $\mathfrak a^\#$ also after deformation. For $Z\in\mathfrak a$ the momentum $U$ of the covector dual to $Z^\#$ belongs to $\mathfrak a$. Thus $Q(U,[Z,W])=Q([U,Z],W)=0$ for all $W\in\mathfrak{spin}(7)$. By the geodesic lemma every one-parameter subgroup in $\mathfrak a$ gives a geodesic through the frame. The abelian orbit is consequently flat and totally geodesic.
\end{proof}

\subsection{The action of \texorpdfstring{$G_2$}{G2}}

The stabilizer of $1\in\OO$ in $\Spin(7)$ is $G_2$. Indeed $g1=1$ implies $gp=\varpi(g)p$ and $g(px)=(gp)(gx)$, and both groups have dimension fourteen, with $G_2$ connected. For $T\in\mathfrak g_2$ we have $v(T^\#)=\ip Z T$. The bivector inner product is $4Q$, so the deformation by $G_2$ at time $3/2$ for $Q$ adds $6|\operatorname{proj}_{\mathfrak g_2}Z|^2$ to $q_{\rm hom}$. This proves \eqref{eq:q0} and the nonnegativity of $g_0$.

\begin{proof}[Proof of Proposition~\ref{prop:flats}]
Fix $b$ in Lemma~\ref{lem:hom} and put $D=D_b$, $Y=Y_b$. The isotropy $\SU(3)$ is transitive on the lines $[b]$ and acts equivariantly on $D_b,Y_b$. Hence every flat plane before the last deformation is a translate of our plane by some $g\in\Spin(7)$. Pulling back by $g$, we keep the plane fixed and deform by the stabilizer of $\psi=g^{-1}1$. In a covector basis with spin momenta $D,Y$ the new momenta are their projections onto the stabilizer algebra.

Let $E\colon\mathfrak{spin}(7)\to\psi^\perp$ be $E(U)=U\psi$. For $\psi=1$ we have $E^*b=D+2Y$ and $EE^*b=3b$. By transitivity on unit spinors and of the stabilizer on the perpendicular unit sphere, $EE^*=3\Id$. Thus $\mathcal P=\Id-E^*E/3$ projects onto $\ker E$. For $T\in\ker E$, invariance of $Q$, $[D,Y]=0$ and $E([T,U])=TE(U)$ give
\[
 Q([\mathcal P D,\mathcal P Y],T)
 =-Q([T,(\Id-\mathcal P)D],(\Id-\mathcal P)Y)
 =-\tfrac13\ip{T D\psi}{Y\psi}.
\]
The stabilizer is transitive on orthonormal pairs in $\psi^\perp$. The squared norm of the projected bracket is therefore a fixed positive multiple of $|D\psi\wedge Y\psi|^2$. The multiple is positive since the stabilizer acts nontrivially.

Since $D^2=-\Id$, the bracket vanishes precisely on the unit eigenspheres of $-DY$. The table in Lemma~\ref{lem:hom} gives
\[
 \begin{array}{c|ccc}
 \text{eigenvalue} & 1 & -1 & 0\\ \hline
 \text{eigenspace} & \Span\{1,b\} & \Span\{i,ib\} & \HH^\perp .
 \end{array}
\]
Writing $\psi_\lambda$ for the corresponding components, we obtain
\[
 |D\psi\wedge Y\psi|^2
 =\sum_{\lambda<\mu}(\lambda-\mu)^2|\psi_\lambda|^2|\psi_\mu|^2 .
\]
This has positive definite normal Hessian along each eigensphere.

Conversely, assume the projections $M_1,M_2$ commute. Parametrize the old abelian orbit by parallel coordinates $s,t$ whose fields are dual to the chosen covectors. Their spin momenta are constant along the orbit, since the generating abelian group fixes them under the adjoint action. The projections are constant as well. Pairing this flat with $\exp(\tfrac32(sM_1+tM_2))$ in the stabilizer gives a horizontal totally geodesic flat for the Cheeger submersion. Its image is flat.

The map $g\mapsto g^{-1}1$ is a submersion with connected fibers diffeomorphic to $G_2$. The stabilizer of our plane is the stabilizer of $[b]$ in $\SU(3)$. It has dimension three and preserves the eigenspaces, since it changes $D,Y$ by the same sign. Taking the preimages of the three eigenspheres and dividing by the free right action of the plane stabilizer gives three compact connected submanifolds of dimensions $12,12,14$. The normal Hessian assertion follows from \eqref{eq:cheeger}. The identity component $\SU(2)$ of the plane stabilizer acts transitively on the unit sphere in $\HH^\perp$, so the last family is one $G_2$-orbit. On this orbit $a=\ip\psi1=0$ and $\rho=-\ip\psi i=0$, since the translated frame is $(g1,gi)$.

It remains to identify the first two components. In the quaternion subalgebra generated by $P$ conjugate both factors by $k$, then change $p$ to $-p$ and, for $\mathcal A$ only, $x$ to $-x$. These isometries of $g_0^{\HH}$ have the respective tori as fixed point sets. Their angular covectors are $(kp,0),(0,kx)$. On a combination with coefficients $s,t$ we have $p\times v_1=sk$ and $H=tk$. The last term in \eqref{eq:slice} equals $4(s+t)^2$ on $\mathcal A$ and $4s^2$ on $\mathcal B$. Both tori have constant metric in angular coordinates.

The footpoint and tangent plane recover $P$ smoothly by adjoining $p$ to the line obtained by projecting the plane onto the first factor. This gives two disjoint embedded compact connected families of dimension $\dim\Gr_2(\R^7)+2=12$. Each contains points with $a^2+\rho^2>0$, so each is open and closed in one of the two twelve-dimensional components. This proves the proposition.
\end{proof}

\section{The least sectional curvature of \texorpdfstring{$g_r$}{gr}}\label{sec:central}

On the orbit $\mathcal C$ we work with $\bar g_r=g_r/8$, whose cometric is $q_r$.

\begin{lemma}\label{lem:central}
On $\mathcal C$ the first variation of sectional curvature vanishes. The coefficient of $r^2$ in the minimum of $\sec_{\bar g_r}$ on each normal disk exceeds $1/100$.
\end{lemma}

\begin{proof}
Put $s=2(1+\delta^2)r$. Only $sB_*$ will contribute to \eqref{eq:min} on $\mathcal C$. The cometric $q_0+sB_*$ is invariant under reflection in $\HH$ followed by the antipodal map on both factors. Its fixed point set is the product of three-spheres
\[
                 (p,x)=(p_1\ell,p_2\ell),\qquad p_1,p_2\in S^3\subset\HH .
\]
Write $v_1=X\ell$, $v_2=Y\ell$, where $X=\lambda p_1$, $Y=\mu p_2$ and $\lambda,\mu\in\Ima\HH$. Put $\lambda'=\bar p_1\lambda p_1$, $\mu'=\bar p_2\mu p_2$ and identify $Z$ with $p_1\wedge X+p_2\wedge Y\in\mathfrak{so}(4)$. Then
\begin{align}
 q_0&=(2-\delta)|X|^2+\delta|Y|^2+2|Z|^2+(4+\delta)|\lambda+\mu|^2,\label{eq:two}\\
 B_*&=\tfrac12\rho\big(\ip\lambda\mu-\ip{\lambda'}{\mu'}\big),\qquad \rho=\ip{p_1}{p_2}.\label{eq:star}
\end{align}
Indeed $pv_1=\lambda'$, $xv_2=\mu'$, $h=0$, $p(v_1x)=(\lambda p_2)\ell$ and $(pv_1)x=(p_2\lambda')\ell$. Pairing $Z$ with the left and right multiplications by $i,j,k$, an orthogonal basis of squared norms two, gives $2|Z|^2=|\lambda+\mu|^2+|\lambda'+\mu'|^2$. Substitution in \eqref{eq:q0} and \eqref{eq:parts} gives the formulas.

Consider the torus
\begin{equation}\label{eq:central-torus}
              p_1=\exp(\xi j),\qquad p_2=\exp(\eta j)(-i).
\end{equation}
Conjugation by $j$ on both factors followed by $p_2\mapsto-p_2$ is an isometry of \eqref{eq:two} fixing precisely this torus. The angular covectors are $(j,0),(0,j)$ in the $(\lambda,\mu)$ coordinates. Since $\bar p_1jp_1=j$ and $\bar p_2jp_2=-j$, the torus is flat and totally geodesic for $\bar g_0$. At $(1,-i)$ its tangent plane projects onto $\R j\ell$ in the first factor. This line is perpendicular to $x$ and $px$, whereas the planes of $\mathcal A$ and $\mathcal B$ there project onto $\R x$ and $\R px$, respectively. We have thus found a representative of $\mathcal C$.

Along \eqref{eq:central-torus} we have $\rho=0$. On every combination of the angular covectors,
\[
 a=b=h=\ip p{v_2}=\ip{v_1}x=\ip{pv_1}{v_2}=0 .
\]
Hence $B_{\HH}(\xi,\cdot)=0$ for either angular covector $\xi$, and the first derivative of $B_{\HH}$ vanishes on two angular arguments. Also $B_*=0$ there. The dual vectors are unchanged and the induced metric stays flat. Since the initial torus is totally geodesic, the Gauss equation gives zero first variation.

To see that we may omit $rB_{\HH}$ in \eqref{eq:min}, take a moving covector frame starting with the angular frame. By the first vanishing above, raising indices with $q_0+sB_*$ and with $q_r$ gives tangent frames agreeing to first order in $r$. Since the initial plane is a critical zero, replacing one frame by the other changes the numerator by $O(r^3)$. Thus we may use the same moving tangent frame for both metrics.

Realize this frame at the center of a moving surface patch starting with a piece of the torus. Keep the patches fixed as $u$ varies in $q_{r,u}=q_0+sB_*+urB_{\HH}$, $0\le u\le1$. Write $\flat_{r,u}$ for metric duality with respect to $q_{r,u}^{-1}$. For tangent fields $U,V$ on the patches the induced metric satisfies
\[
 \partial_u g_{r,u}^{\rm ind}(U,V)
 =-rB_{\HH}\big(U^{\flat_{r,u}},V^{\flat_{r,u}}\big)=O(r^3)\quad\text{in }C^2,
\]
since each summand in \eqref{eq:BH} contains two factors vanishing along the initial patch. The coefficient of $r$ in $\partial_u(q_{r,u}^{-1})$ vanishes with one tangent argument. Its normal derivative vanishes on two tangent arguments by \eqref{eq:BH}, and its tangential derivative vanishes with one tangent argument by total geodesy. Thus the Koszul formula gives $\partial_u\II_{r,u}=O(r^2)$. Since $\II_{r,u}=O(r)$, the terms in the Gauss equation involving $\II_{r,u}$ change by $O(r^3)$ as well. This gives the same quadratic coefficient for both metrics. For $q_0+sB_*$ we can now average the velocity under the involution fixing $S^3\times S^3$. It suffices to work in this product.

Let $\widehat g_s$ have cometric $(2-\delta)|X|^2+\delta|Y|^2+sB_*$ on $S^3\times S^3$. It is invariant under simultaneous left and right quaternion multiplication by \eqref{eq:star}. The remaining terms in \eqref{eq:two} are obtained by Cheeger deformation, first by diagonal $\SO(4)$ at time $2$ for the bivector inner product, then by diagonal left multiplication at time $4+\delta$ for the unit quaternion metric. For a moving covector frame starting at the angular frame over $(1,-i)$, with diagonal momenta $Z_1,Z_2$, \eqref{eq:cheeger} bounds the numerator from below by
\[
                         N_{\widehat g_s}+2|[Z_1,Z_2]|^2 .
\]
Write $g=\widehat g_0$ for the scaled round product and $U,V$ for the $g$-duals of the moving frame. We claim that
\begin{equation}\label{eq:torusgain}
 N_{\widehat g_s}=N_g-\tfrac s2\Hess_g\rho(U,V)+\tfrac{s^2}{8}+O(s^3).
\end{equation}

At the moving point take the disk $(u,v)\mapsto\exp^g(uU+vV)$. Initially it lies in \eqref{eq:central-torus}, so $\rho=O(s)$ on these disks with all derivatives. Write $\widehat g_s=g+s\rho h_2+O(s^2\rho^2)$ by inverting the cometric. On the initial disk the coordinate fields are parallel, and by \eqref{eq:star} the only nonzero entry of $h_2$ on them is the mixed entry $-1/2$. Thus modulo $O(s^3)$ in $C^2$ only the mixed coefficient of the induced metric changes, by $-s\rho/2$. At the center the first derivatives of the induced $g$-metric vanish. The mixed second derivative therefore changes the intrinsic curvature numerator by $-s\Hess_g\rho(U,V)/2+O(s^3)$.

The disk has zero second fundamental form at the center for $g$. For $\widehat g_s$ the Koszul formula gives only one entry to first order, $\II(U,V)=s\nabla_g\rho/4+O(s^2)$. Since $|\nabla_g\rho|^2=2(1-\rho^2)$, its square contributes $s^2/8+O(s^3)$ to the ambient numerator. Replacing $U,V$ by the $\widehat g_s$-duals affects the numerator by $O(s^3)$, since the vectors differ by $O(s^2)$ and the initial plane is a critical zero. This proves \eqref{eq:torusgain}.

Write the moving covectors as $(X_i,Y_i)$, $i=1,2$. Then $X_2,Y_1=O(s)$ and $U=((2-\delta)X_1,\delta Y_1)$, $V=((2-\delta)X_2,\delta Y_2)$. The Hessian of $\rho$ in either factor is $-\rho$ times the unit metric, and its mixed Hessian is the Euclidean pairing. Consequently
\begin{align*}
 \Hess_g\rho(U,V)
 &=\delta(2-\delta)\ip{X_1}{Y_2}+O(s^2)\\
 &=\delta(2-\delta)\ip{[Z_1,Z_2]}{p_1\wedge p_2}+O(s^2).
\end{align*}
For the last equality use
\[
 \ip{[Z_1,Z_2]p_1}{p_2}
 =\ip{Z_1p_1}{Z_2p_2}-\ip{Z_2p_1}{Z_1p_2}.
\]
Both $Z_2p_1$ and $Z_1p_2$ vanish initially. Also $Z_1p_1=X_1-\ip{Y_1}{p_1}p_2+O(s^2)$ and similarly for $Z_2p_2$. The corrections pair to zero to first order.

Since $N_g\ge0$ and $|p_1\wedge p_2|\le1$, completing the square in the bracket gives the lower bound
\[
 s^2\left(\frac18-\frac{\delta^2(2-\delta)^2}{32}\right)+O(s^3)
\]
for the numerator. The coefficient exceeds $3/25$ and the initial squared area is $8(6+2\delta)-(4+\delta)^2<33$. As $s=2(1+\delta^2)r$, \eqref{eq:min} gives a coefficient greater than $12/(25\cdot33)>1/100$ in the minimum of $\sec_{\bar g_r}$.
\end{proof}

\subsection{The two families of tori}\label{sec:disks}

Fix a plane in $\mathcal A$ or $\mathcal B$ and take the quaternion subalgebra generated by $P$. Reflection in this subalgebra fixes the plane pointwise, hence also the minimizing plane on its normal disk. In particular, the minimum on the disk is attained in $S^2\times S^3$. The fixed part of the disk is the normal disk for the restricted family, since the reflection preserves the tangent and normal spaces and commutes with the auxiliary exponential map. Each restricted family has dimension four, two for $P\subset\Ima\HH$ and two for the point on the torus.

Changing quaternion basis we may take $p=i$, $P=\Span\{i,j\}$ and $k=ij$. The centers are represented by
\begin{equation}\label{eq:centers}
 \mathcal A:\quad x_0=-si+cj,\qquad
 \mathcal B:\quad x_0=s+ck,\qquad s^2+c^2=1.
\end{equation}
On the quaternionic product the maps used to fix the tori in Proposition~\ref{prop:flats} take $g_r^{\HH}$ to $g_{-r}^{\HH}$. Thus the two minima on the respective disks are even in $r$. Conjugation by $i$ reverses the sign of $c$, and the second antipodal map reverses both signs. Hence, with $w=s^2/c^2$ and the convention $w=\infty$ if $c=0$, we may write
\begin{equation}\label{eq:profiles}
 10^9\min_{\rm disk}\sec_{g_r}=r^2 K_\nu(w)+O(r^4),\qquad \nu=\mathcal A,\mathcal B .
\end{equation}
Here we use the normalization of Theorem~\ref{th:main}.

\begin{lemma}\label{lem:orbit-angle}
$K_{\mathcal A}$ is strictly increasing and $K_{\mathcal A}(0)>5$. The function $K_{\mathcal B}$ has a unique minimum, attained at a nondegenerate interior point $w_0$, with
\[
 0.22346<\frac{w_0}{1+w_0}<0.22347,\qquad
 4.68152<K_{\mathcal B}(w_0)<4.68156 .
\]
\end{lemma}

\begin{proof}
The calculation in Appendix~\ref{sec:angular} gives $K_\nu=P_\nu/((1+w)^2D_\nu)$, with positive coefficients, $D_\nu(0)=1$ and $P_{\mathcal A}(0)>5$. The derivative has the sign of
\[
 T_\nu=(1+w)(P_\nu'D_\nu-P_\nu D_\nu')-2P_\nu D_\nu .
\]
In ascending powers of $w$ all six coefficients are positive for $\mathcal A$. For $\mathcal B$ the first two are negative and the other four positive. Thus $T_{\mathcal B}(w)/w$ has positive derivative and ranges from $-\infty$ to $+\infty$ on $(0,\infty)$. The bounds follow by substitution at the rational endpoints in Appendix~\ref{sec:angular}.
\end{proof}

\begin{proof}[Proof of Theorems~\ref{th:main} and~\ref{th:orbits} and Corollary~\ref{cor:quaternion}]
By Lemma~\ref{lem:central} the coefficient of $r^2$ for $g_r$ exceeds $1/800$ on $\mathcal C$. It exceeds $5\cdot10^{-9}$ on $\mathcal A$ and its least value on $\mathcal B$ is $\kappa=10^{-9}K_{\mathcal B}(w_0)$. Compactness makes all the estimates uniform. Lemma~\ref{lem:reduce} proves positivity, puts every global minimum on a disk centered in $\mathcal B$ and gives \eqref{eq:bound}.

For $\mathcal B$ the left hand side of \eqref{eq:profiles} divided by $r^2$ extends analytically in $(r^2,w)$ near $(0,w_0)$. Uniform convergence and uniqueness of the minimum of $K_{\mathcal B}$ put every minimizing center in this neighborhood. The implicit function theorem gives a unique minimizing ratio $w(r^2)=w_0+O(r^2)$.

Choose $c>0$ in \eqref{eq:centers} by reversing $j$ if necessary. For each sign of $s$ the centers form one $G_2$-orbit by transitivity on orthonormal pairs. The disk minimizers do likewise by uniqueness and equivariance. Both signs occur, since on the quaternionic product the second antipodal map interchanges the branches. On the positive branch put $(a(r),b(r))=(\Rea x,\ip p x)$ at the footpoint. These functions are analytic, with $a(0)^2=w_0/(1+w_0)$ and $b(0)=0$. The first antipodal map takes $r$ to $-r$ and preserves this branch, so $a$ is even and $b$ odd. On the other branch both invariants change sign.

The two invariants determine the Gram matrix of $p,\Ima x$. These vectors remain independent and generate the quaternion subalgebra used above. Orthonormalizing the pair identifies each footpoint orbit with $V_2(\R^7)$. Its stabilizer fixes the quaternion subalgebra pointwise, hence fixes the minimizing plane. The footpoint projection is therefore a diffeomorphism on each orbit. The Hessian is positive definite on the normal disk, and the second derivative in the remaining transverse variable $w$ after minimization is positive. Completing the square in the disk variables shows that the kernel of the full Hessian is precisely the orbit tangent space.

Finally $G_2$ is transitive on quaternion subalgebras, so every one of the corresponding totally geodesic products contains a minimizing plane. This gives equality of the least curvatures. The remaining assertions of the corollary follow from \eqref{pull} and the restriction of \eqref{eq:metric} in Section~\ref{sec:metric}.
\end{proof}

\section{Isometries and submersions}\label{sec:actions}

Throughout this section $(M,G)$ denotes either $(S^2\times S^3,\SO(3))$ or $(S^6\times S^7,G_2)$, with the diagonal action. We write $n=2,6$, respectively. The orbit space is the closed disk parametrized by $(a,\rho)=(\Rea x,\ip p x)$. Indeed, these two numbers determine the Gram matrix of $p,\Ima x$. The orbits over the boundary are the spheres in
\begin{equation}\label{eq:boundary}
       \Sigma=\{(p,\cos t+p\sin t):p\in S^n,\ t\in\R/2\pi\Z\}.
\end{equation}

\begin{proof}[Proof of Theorem~\ref{th:isom}]
Let $I$ be the identity component of the isometry group of a $G$-invariant metric of positive curvature. Its cohomogeneity is at most two. The classifications in \cite{WZ, GWZ} exclude cohomogeneity zero and one. Indeed, in dimensions five and thirteen, their simply connected examples are spheres and, in dimension thirteen, Bazaikin spaces, including the Berger space. All the Bazaikin spaces have nonzero second Betti number \cite{GR}.

Thus $I$ and $G$ have the same orbits. Indeed, a principal $G$-orbit is open and closed in the connected $I$-orbit containing it, and the assertion follows on the remaining orbits by continuity. In particular, $I$ preserves each sphere in \eqref{eq:boundary}. Its induced metric is round up to scale by isotropy. The curves with $p$ fixed in \eqref{eq:boundary} are orthogonal in $\Sigma$ to the spheres, since the stabilizer of $p$ fixes no nonzero tangent vector to $S^n$. An element of $I$ fixing one of the spheres pointwise therefore fixes $\Sigma$ pointwise.

The kernel of restriction to one sphere is trivial. Otherwise, its fixed-point set would have $\Sigma$ as a component. In fact, the kernel is normal in $I$, and its fixed subspace in the normal space to $\Sigma$ is invariant under the stabilizer of $p$ in $G$. The latter acts irreducibly, by $\SO(2)$ on $\R^2$ or $\SU(3)$ on $\mathbb C^3$. Fixing the whole normal space would force each element of the kernel to be the identity. However, a fixed point component is totally geodesic and $\Sigma\cong S^n\times S^1$ has infinite fundamental group, contrary to Bonnet--Myers.

We have proved $G\subset I\subset\SO(n+1)$. For $n=2$ we are done. For $n=6$ the complement of $\mathfrak g_2$ in $\mathfrak{so}(7)$ is the irreducible seven-dimensional module $\operatorname{im} C^*$. The only other possibility is $I=\SO(7)$. At a point of $\Sigma$ its isotropy $\SO(6)$ would act on the tangent space as the sum of the standard representation, a trivial line and the six-dimensional normal representation. The latter is nontrivial on $\SU(3)$, so simplicity makes its differential an automorphism of $\mathfrak{so}(6)$. A circle rotating one coordinate two-plane would then rotate one two-plane in the normal space as well. Indeed, the differential preserves the Killing form, and the integral rotation speeds of the circle's image have sum of squares equal to one.

The component $N$ of the fixed point set of this circle through our point would have dimension nine. By Wilking's connectedness lemma \cite{Wilking03} the inclusion $N\hookrightarrow M$ is $6$-connected. Thus $N$ is $5$-connected and $H_6(N;\Z)\to H_6(M;\Z)=\Z$ is onto. This contradicts $H_6(N;\Z)\cong H^3(N;\Z)=0$. Hence $I=G_2$. Finally, every Killing field is tangent to each even-dimensional sphere in \eqref{eq:boundary} and must vanish somewhere on it.

We now consider the specific metrics of Theorem~\ref{th:main} and Corollary~\ref{cor:quaternion}. Every isometry normalizes $G$. Since $G$ has only inner automorphisms, up to composition with an element of $G$ we may suppose that the isometry commutes with $G$.

We begin on the quaternionic product. On $\Sigma$ our isometry has the form $(p,t)\mapsto(\pm p,\psi(t))$. We first show that $\psi(t)=t$ or $t+\pi$. Put $c=2+\delta$, $d=2+2\delta$, $e=1+\delta^2$, $u=\sin^2t$ and $v=\sin t\cos t$. The induced metric on $\Sigma$ for $g_r^{\HH}/8$ is
\begin{equation}\label{eq:warp}
 \frac{\dd t^2}{40}+F(t)g_{S^2},\quad
 F(t)=\frac{d-2\delta u+(1+\delta)rv}
 {8d-c^2-(8\delta+e^2r^2)u+\big(8(1+\delta)-2ce\big)rv}.
\end{equation}
For the computation, identify $p^\perp\subset\Ima\HH$ with a complex line by $Jw=p\times w$. With $m=v+uJ$, an orbit velocity $w$ has components $(w,mw)$ in the coordinates $(\dot p,\dot x\bar x)$. In the dual coordinates $(v_1,H)$ the part of $q_r$ on these two complex lines is
\[
 8|v_1|^2+2\ip{(cJ+4m+reJm)v_1}{H}
                +\big(d+4u+(1+\delta)rv\big)|H|^2 .
\]
The remaining line $H\in\R p$ is orthogonal and has coefficient 40. Inverting the two-by-two Hermitian matrix and evaluating on $(w,mw)$ gives \eqref{eq:warp}.

Thus $\psi$ is an isometry of the parameter circle preserving $F$. The determinant of the two coefficient vectors of $u,v$ in the numerator and denominator is
\[
               r\big(4\delta(ce-2(1+\delta))+(1+\delta)e^2r^2\big)\ne0
\]
for all sufficiently small $r\ne0$. In particular, $F$ is nonconstant. If a reflection preserved $F$, shifting the origin to a fixed point and comparing $F(t)$ with $F(-t)$ would make the two coefficient vectors of $\cos 2t,\sin 2t$ dependent. Moreover, the maximum is attained at a unique point modulo $\pi$, since the numerator minus the maximum times the denominator is a nonconstant affine function of $(\cos 2t,\sin 2t)$, nonpositive and vanishing there. This proves the assertion on $\psi$.

Composing with the second antipodal map we may assume $\psi(t)=t$. It now preserves every orbit near $\Sigma$. Indeed, it preserves each boundary orbit, and the isotropy there acts transitively on the normal unit circle to $\Sigma$. By analyticity, it preserves $a,\rho$ everywhere.

Subtract the last Cheeger term $4|p\times v_1+\Ima x\times\Ima v_2|^2$ from the restriction of $q_r$ to the quaternionic product. The result is positive definite for small $r$ and is still preserved by our isometry, since the term subtracted is the squared momentum for simultaneous rotations. Let $J$ be the matrix giving, for this metric, the squared length of the action field with angular velocity $z\in\R^3$ as $z^TJz$. The isometry preserves $J$ and its derivatives along the gradients of $a$ and $\rho$. Under rotations, these three matrices transform by conjugation.

It suffices to check that their common stabilizer in $\SO(3)$ is trivial at $r=0$ and $(p,x)=(i,j)$. Indeed, this persists in a neighborhood for small $|r|$, as shown by the calculation below. Since our isometry maps each point to its own orbit, it then fixes an open set pointwise.

Write $u=\Ima x$, $\Pi=\Id-pp^T$, $TH=u\times(aH-u\times H)$, $\mu=(d-c^2/4)^{-1}$ and $\nu=1/40$. The momentum in \eqref{eq:slice} is $p\times v_1+TH$. At $r=0$, completing the square in $p\times v_1$ gives
\[
 J=\tfrac14\Pi+(T-\tfrac c4\Pi)(\mu\Pi+\nu pp^T)(T-\tfrac c4\Pi)^T .
\]
At $(i,j)$ this is $\operatorname{diag}(\nu,d\mu/4,\mu/2)$, with distinct entries. In the coordinates $(p\times v_1,H)$ the differentials of $a,\rho$ there are $(0,-j),(k,-k)$. Their gradients in the metric just defined have velocities $(\dot p,\dot x)=(ck,d)$ and $((4-c)j,\delta i)$, respectively. Differentiation gives
\[
 (\dd J(\nabla a))_{13}=-\delta(\nu+\delta\mu/2),\qquad
 (\dd J(\nabla\rho))_{12}=-\delta(\nu-\delta\mu/2).
\]
Both entries are nonzero. A rotation preserving $J$ is diagonal in its eigenbasis. The last two identities force all signs to agree, hence all are positive. This proves the assertion and finishes the quaternionic case.

An isometry commuting with $G_2$ preserves each quaternionic product, being equivariant under the reflection defining it. Its restriction to each product commutes with $\SO(3)$, and the restrictions agree on the choice of sign at $x=1$. These products cover $M$. The second antipodal map reverses $B_*$ and preserves $B_{\HH}$. As $B_*$ is not identically zero, this map is excluded in dimension thirteen for $r\ne0$.
\end{proof}

\begin{corollary}\label{cor:free}
For small $r\ne0$ no nontrivial group acts freely by isometries of $g_r$. On the quaternionic product the only nontrivial group acting freely by isometries is generated by the second antipodal map.
\end{corollary}

\begin{proof}
Every element of the diagonal group fixes a point on $x=1$, since a rotation in odd-dimensional Euclidean space fixes a unit vector. A group acting freely by isometries on the quaternionic product therefore injects into the group of components. An involution $(p,x)\mapsto(Rp,-Rx)$ with $R\ne\Id$ fixes a point by taking $p$ on the axis and $x$ an imaginary unit perpendicular to it.
\end{proof}

\subsection{The Hopf actions}\label{sec:hopf}

Consider the free action $(p,x)\cdot e^{it}=(R_{-mt}p,xe^{it})$ on $S^2\times S^3$, where $R_\theta$ rotates about $i$ through angle $\theta$ and $m\in\Z$. The map $[p,x]\mapsto xi\bar x$ makes the quotient an $S^2$-bundle. Its clutching loop is $t\mapsto R_{mt}$ up to inversion. Since $\pi_1(\SO(3))=\Z/2$, even weights give $S^2\times S^2$ and odd weights give the first Hirzebruch surface $\CP^2\#\overline{\CP}^{\,2}$ up to diffeomorphism \cite{Otoba}. In this convention quaternionic conjugation by $e^{it}$ has weight two. The definite form of $\CP^2\#\CP^2$ excludes a bundle structure, since the fiber represents a nonzero class of square zero.

In dimension thirteen identify $\OO$ isometrically with $\HH^2$, sending $1$ to $(1,0)$, and use componentwise right multiplication by $z\in S^3$. For a representation $R\colon S^3\to\SO(7)$ the free action $(p,x)\cdot z=(R(z)^{-1}p,xz)$ gives an $S^6$-bundle over $S^4$, in particular $S^6\times S^4$ for $R$ trivial.

\begin{proposition}\label{prop:hopf}
For $g_r$ and $g_r^{\HH}$, no metric on the orbit space makes any of these orbit maps a Riemannian submersion.
\end{proposition}

\begin{proof}
Let $L$ be the real two- or four-plane whose unit sphere is the Hopf orbit through $1$. Choose a unit $v\perp L$ and a unit imaginary $p\perp v$. At $(p,1)$ the covector $(0,v)$ annihilates the orbit. It is the pullback of a quotient covector, whose pullback at the translate by $z$ is $(0,vz)$ by orthogonality of the action. We use the indicated Hopf coordinates for this multiplication. Choose $z$ so that the second point of the orbit is perpendicular to $1$. Both this point and $vz$ are imaginary and orthonormal. At the first point \eqref{eq:metric} gives $q_r(0,v)=2+2\delta$. At the second it gives $q_r(0,vz)\ge6+2\delta$, since $|Z|=|CZ|=1$ and the variation vanishes. This contradicts \eqref{pull}.
\end{proof}

\section{Holonomy of the first projection}\label{sec:factor}

We compute holonomy on the fiber over $i$, using horizontal lifts of piecewise smooth loops. By a smooth family of dimension $m$ we mean a smooth $m$-parameter family of holonomy maps whose evaluation at finitely many points has rank $m$ at some parameter.

\subsection{Horizontal transport}

By \eqref{eq:metric} the lift of $X\in T_pS^6$ is $(X,T_X^{(r)}(x))$, where, writing $P_x$ for orthogonal projection onto $x^\perp$ and $\tau=r(1+\delta^2)/8$, we have
\begin{align}
 8T_X^{(0)}(x)&=(2+\delta)p(Xx)+6\big(\ip p x X-\ip X x p\big)-2(pX)\times\Ima x,\label{eq:transport}\\
 T_X^{(r)}(x)&=T_X^{(0)}(x)+\tau P_x\big(\ip{X}{x}\,1+\rho pX\big)+\tfrac\tau2\rho[p,x,X].\notag
\end{align}
In particular $T_X^{(0)}$ is a skew endomorphism in $\mathfrak{spin}(7)$. Indeed $L_pL_X\in\mathfrak{spin}(7)$ and the last two terms in \eqref{eq:transport} give $6\operatorname{proj}_{\mathfrak g_2}(p\wedge X)$.

Fix $\HH$ containing $i$. For $u\in S^3\subset\HH$ the automorphism
\[
      \Phi_u(a+b\ell)=u a\bar u+(b\bar u)\ell
\]
carries $i$ to $ui\bar u$. Take $X=j$ or $k$, put $K=iX$, and follow the base curve $p=ui\bar u$ with $u'=uK/2$. For a horizontal lift write $x=\Phi_u(y)$. By equivariance $y'=T_X^{(r)}(y)-\left.\frac{\dd}{\dd t}\right|_0\Phi_{\exp(tK/2)}(y)$. With $y=a+b\ell$ the result is
\begin{equation}\label{eq:rotating}
 \begin{aligned}
 a'&=A_X a-\ip{A_Xa}a a,\\
 b'&=-\ip{A_Xa}a b-\big(\delta/8+\tau\ip i a\big)bK,\\
 A_X a&=\tfrac\delta8 Ka+\tfrac14 aK+\tau\big(\ip{X}{a}\,1+\ip i a K\big).
 \end{aligned}
\end{equation}
Here $a,b$ are quaternionic coordinates in the moving frame. To check the second line, on $\HH\ell$ we have $i(X(b\ell))=-(bK)\ell$ and $[i,b\ell,X]=-2(bK)\ell$. In the first line the scalar term comes from $P_y$. In particular $\tr A_X=0$.

We concatenate arcs corresponding to $X=j,k$ for arbitrary real times. On the group variable $u^{-1}$ their flows are left multiplications by $\exp(-tK/2)$. A word returning this variable to $1$ gives a holonomy map on the fiber. We use the elementary fact that one-parameter subgroups generating the Lie algebra of a connected Lie group generate the group. Indeed the span of the conjugates of their generators by words is stable under the brackets with the generators. Choosing a basis among these conjugates and multiplying their flows gives a submersion at the identity. In particular, near the identity the words may be chosen smoothly in the endpoint.

\subsection{The initial holonomy}

At $r=0$ the transformations of $y$ in \eqref{eq:rotating} have the form
\[
           a+b\ell\longmapsto v a\bar w+(b\bar v)\ell .
\]
The generators for $(u^{-1},v,w)\in(S^3)^3$ are $(-K/2,\delta K/8,-K/4)$ for $K=k,-j$. They generate the whole Lie algebra. Indeed repeated double brackets give the same axes with the three speeds raised to successive odd powers, up to common factors. The three squared speeds are distinct and nonzero, so the Vandermonde matrix is invertible. Bracketing the separated axes gives the third axis in each factor.

For $u=1$ this gives all of $\SO(4)$ on $\HH$. On $\OO$, by varying $\HH$ we obtain in particular $D_b,Y_b$ of Section~\ref{sec:g2} for every unit $b\perp1,i$. The $Y_b$ generate $\mathfrak{su}(4)$, since in a unitary basis starting with $1$ they give the skew Hermitian matrices coupling the first coordinate to each of the other three, and their brackets give the remaining entries. The $D_b$ span its orthogonal complement in $\mathfrak{spin}(7)$. Thus the initial holonomy groups are exactly $\SO(4)$ and $\Spin(7)$.

\subsection{Holonomy on the quaternionic product}

For $b=0$ one simply normalizes the linear flow $\exp(tA_X)a$ to have unit length. Along an arbitrary base path the lift on $\HH$ is again the tangent projection of a traceless linear field, so transport is induced by a matrix of determinant one. We show that $A_j,A_k$ generate $\mathfrak{sl}(4,\R)$ for small nonzero $r$.

Otherwise, passing to a subsequence of constant dimension as $r\to0$, the generated algebras would converge in a Grassmannian to a proper subalgebra containing $\mathfrak{so}(4)$, by the computation at zero. The limit must be $\mathfrak{so}(4)$, since the traceless symmetric matrices form an irreducible $\SO(4)$-module. In convergent bases the Killing forms would thus be negative definite for large indices. The corresponding simply connected groups are compact, so their representations preserve inner products.

On the other hand $[A_j,A_k]$ preserves $\Span\{1,i\}$. In this basis its diagonal entries are $-(2+\delta)\tau/4$ and $-(2-\delta)\tau/4$, directly from \eqref{eq:rotating}. Its trace on this plane is $-\tau\ne0$, a contradiction. The generated algebra in $\mathfrak{su}(2)\oplus\mathfrak{sl}(4,\R)$ projects onto both simple, nonisomorphic factors, so is their sum. Returning $u$ to $1$ therefore realizes the full normalized action of $\mathrm{SL}(4,\R)$ on $S^3$. On $\RP^3$ the action factors through $\mathrm{PSL}(4,\R)$.

\subsection{Holonomy on the seven-sphere}

On $b\ne0$ put $q=a/|b|\in\HH$ and $v=b/|b|\in S^3$. Equation~\eqref{eq:rotating} becomes
\[
 F_X(q,v)=\left(A_X q,-\left(\tfrac\delta8+\tau\frac{\ip i q}{\sqrt{D(q)}}\right)vK\right),
             \qquad D(q)=1+|q|^2 .
\]
For $\tau\ne0$ the brackets $\operatorname{ad}_{F_j}^m F_k$, $m\ge1$, are linearly independent. We give the details. Write a field as $(Lq,vB(q))$. In the second entry of a bracket one differentiates the two coefficients along the linear fields and adds their quaternionic commutator. Put $D_X'=\dd D(A_Xq)$. In $[F_j,F_k]$ the coefficient of $D^{-3/2}$ is
\[
       \tfrac\tau2\ip i q\big(D_j'(-j)-D_k' k\big).
\]
All other terms have denominator at most $D$. Each further bracket with $F_j$ increases the highest exponent $h$ of $D$ in the denominator by one, multiplying its coefficient by $-hD_j'$. The commutator increases the exponent by at most $1/2$, and differentiating the coefficient of $F_j$ gives at most $3/2$.

On the line $q=t(i+k)$ we have $D=1+2t^2$, $\ip i q=t$ and $D_j'=2\tau t^2$. Multiplying a putative relation by the highest power of $\sqrt D$ and approaching a complex zero of $D$ leaves precisely the leading term, which is nonzero by the displayed formula.

To pass from brackets to holonomy maps, include the $u^{-1}$ variable in the two flows. The span of their infinitesimal generators conjugated by words is infinite dimensional. Otherwise this span would be closed, and differentiation of conjugation by the generating flows would put all iterated brackets in it. Its projection onto the first group factor spans $\mathfrak{su}(2)$. For any $m$ choose $m+3$ independent conjugates including three projecting to a basis, and multiply their flows with separate time parameters. Requiring return to $u=1$ cuts out a smooth $m$-dimensional family near zero. Its derivatives on the fiber are independent, since the derivatives on the first factor now vanish. Evaluation at finitely many points detects this independence. Thus the holonomy contains families of arbitrarily large dimension. In particular, by Sard's theorem, no finite-dimensional Lie group action contains all these maps.

The loops used on the quaternionic product also act on the seven-sphere and restrict to the same maps on $S^3$. The normalized action of $\operatorname{diag}(e^t,e^{-t},1,1)$ has derivative of norm at least $e^{2t}$ at the second coordinate vector for $t>0$. Hence both submersions have unbounded holonomy derivatives, independently of the choice of a metric on the compact fiber.

\subsection{Intermediate submersions}

Suppose $\pi_1=\beta\circ f$ with $f$ a Riemannian submersion. The distribution $\mathcal D=\ker\dd f$ lies in the vertical bundle of $\pi_1$. The horizontal lift of each base field is $f$-projectable, since it is dual to the pullback of a one-form from the intermediate space. Thus holonomy preserves $\mathcal D$. At $r=0$ the holonomy stabilizers at $1$ are $\SO(3)$ and $G_2$, respectively, acting irreducibly on the tangent spaces of the fibers. This excludes intermediate rank.

The construction at $r=0$ gives smooth families of loops realizing local coordinates in the holonomy group. Choose parameters for which evaluation at $1$ is a submersion and the remaining parameters give local coordinates in the stabilizer. For nearby metrics making $\pi_1$ Riemannian, lift the same loops. By smooth dependence for ordinary differential equations and the implicit function theorem we can adjust the first parameters to keep the endpoint of $1$ fixed. A finite set of stabilizer elements near the identity already acts irreducibly, by compactness of the Grassmannians of proper nonzero subspaces. Their differentials retain this property for nearby metrics. This proves the last assertion of Theorem~\ref{th:factor}, also on the quaternionic quotient by lifting to its double cover.

\section{The nontrivial sphere bundle over the round two-sphere}\label{sec:twisted}

Let $\xi$ be the nontrivial oriented Euclidean three-plane bundle over $S^2$ and $E=S(\xi)$. Orient $\mathcal V=\ker\dd\pi$ by the outward normal, so that $\mathcal V\oplus\R\cong\pi^*\xi$. We shall use two transports. Horizontal lifting gives a map between fibers of $\pi$. The vertical projection $D$ of the Levi-Civita connection gives parallel transport between vertical tangent spaces. Even along a closed horizontal lift the latter transport may be nontrivial.

\begin{lemma}\label{lem:two-loops}
Suppose $\pi\colon E\to S^2$ is a Riemannian submersion onto the unit sphere. There are at least two geometrically distinct closed horizontal lifts $c\colon\R\to E$ of unit speed great circles along which $D$-parallel transport is $-\Id$ after one turn. Let $X=\dot c$, let $Y$ be the horizontal lift of the positive quarter turn of $\dd\pi X$ and put $a=(\nabla_XY)^{\mathcal V}$. Along each such parametrization there is a $D$-parallel vertical unit field $V$ with $V(t+2\pi)=-V(t)$ satisfying
\begin{equation}\label{eq:moment}
  \int_0^{2\pi}\ip a V\cos(t/2)\,\dd t
  =\int_0^{2\pi}\ip a V\sin(t/2)\,\dd t=0 .
\end{equation}
\end{lemma}

\begin{proof}
We orient a great circle by specifying the pole $n$ of its left hemisphere. Let $c$ be a closed horizontal lift. Extend it as a section over that hemisphere, which is possible since the fiber is simply connected. In an oriented orthonormal frame of $\mathcal V$ over the section let $\alpha$ be the total angle of $D$-parallel transport along the boundary, keeping track of full turns. The angle is well defined modulo $4\pi$. Indeed two choices of filling give angles differing by $2\pi$ times the Euler number on the sphere obtained by gluing the fillings with opposite orientations. The glued sphere projects into a disk, so the Euler number is even, being twice the degree of its projection to the fiber in a trivialization. Local smooth choices of fillings give smooth dependence modulo $4\pi$.

Reversing the circle replaces $\alpha$ by $2\pi-\alpha$ modulo $4\pi$. This time the two fillings give a section over the whole sphere. On a section the clutching loop of $\mathcal V$ in $\SO(2)$ maps to that of $\xi$ in $\SO(3)$, so the Euler number is odd. Thus each of the two conditions $\alpha=\pi$ and $\alpha=-\pi$ is independent of orientation.

Fix $\alpha_0=\pi$ or $-\pi$ and write $\alpha=\alpha_0+\delta$ near this value. For $v\in\mathcal V_{c(0)}$ put $V_v(t)=P_t R_{-t\delta/(2\pi)}v$, where $P_t$ denotes $D$-parallel transport and $R$ denotes rotation in the initial vertical plane. Thus $V_v(t+2\pi)=-V_v(t)$. Let $d$ be the determinant of the linear map sending $v$ to the two integrals in \eqref{eq:moment} with $V_v$ in place of $V$. Changing the initial point acts by rotations on both spaces. Indeed the corrected transport identifies the domains isometrically and a shift of the sine and cosine rotates the two integrals, whose integrands are periodic. Replacing $n$ by $-n$ multiplies $(\delta,d)$ by $-\Id$. Indeed $a$ is unchanged, the corrected fields are traversed backwards and the sine integral changes sign. We look for a closed lift with $\delta=d=0$, counting lifts without an orientation or an initial point.

First take the quotient of the round product by the circle of weight one in Section~\ref{sec:hopf} and rescale to have unit round base. Horizontal transport around a great circle rotates the fiber through $\pi$, by the Hopf fibration. Its only fixed points are the two poles, with return differential $-\Id$. Transport acts by isometries, so the fibers are totally geodesic and the differential of transport agrees with $D$-parallel transport. On the two pole sections $D$ is the connection of the Hopf line and its conjugate, so $\alpha=\pi,-\pi$, respectively, up to interchanging the poles. Indeed their curvatures are constant with integrals $\pm2\pi$ over the sphere. Also $a=0$ at the poles. For each $\alpha_0$ the closed lifts in question therefore form one copy of $\RP^2$.

We count modulo two, since we cannot assume that the fixed points vary smoothly. Join this initial metric to the given one by interpolating the cometrics, with the path constant near its ends. At the initial end use $\delta=\eta n_1$, $d=\eta n_2$ in place of the two equations, where $\eta>0$ is small. Since $\delta=d=0$ there, the zeros are $n=\pm e_3$. The differentials of $n_1,n_2$ are independent at both points, giving one transverse zero on $\RP^2$. Decrease $\eta$ smoothly to zero before the final end. Suppose there is no solution at that end.

For completeness, choose locally an orientation and a starting point on each circle. If $H$ denotes the return map in the fiber over this point, the return equation is $H(y)=y$. To vary the endpoint arbitrarily, change the horizontal spaces by the graphs of vertical-valued one-forms supported over a short arc away from the starting point, keeping the base and fiber metrics fixed. Indeed, the endpoint variation is the integral of this change along the lift transported by the differentials of the remaining transport maps. These are isomorphisms. By compactness finitely many such variations suffice and Sard's theorem gives transversality, including at the final end. The initial end is already transverse, since $\dd H-\Id=-2\Id$ at the poles, and we leave it fixed. Absence of solutions of the full system at the final end persists under small perturbations by compactness.

The closed lifts now form a compact three-manifold with boundary, parametrized locally by the two circle variables, the path parameter and the two fiber variables subject to the return equation. The charts agree by transport to the new starting point, and compactness follows by continuous dependence of the lifts. The choice of pole $n$ gives a double cover of the space of unoriented lifts. Write $\ell$ for the associated sign line. Near $\alpha_0$ both $(\delta,d)$ and $(\delta-\eta n_1,d-\eta n_2)$ define sections of $\ell\oplus\ell$. Adding independent small linear functions of $n$ to the two components of the latter section, with cutoffs away from the ends, makes it transverse by Sard's theorem. Its zeros stay away from the boundary of the chosen angle neighborhood. The zero set is therefore a compact one-manifold with just the one boundary point at the initial end, a contradiction for each $\alpha_0$. At a solution $\delta=d=0$ a unit vector in the kernel of the integral map gives $V$.
\end{proof}

\begin{proof}[Proof of Theorem~\ref{th:twisted}]
Rescale the base and the total space so the base has curvature one and $L=2\pi$. Along either lift in Lemma~\ref{lem:two-loops} let $S U=(\nabla_U X)^{\mathcal V}$ for $U$ vertical, using a basic extension of $X$. This is a symmetric endomorphism. A prime denotes covariant differentiation by $D$ along $c$. For $R_X=R(\,\cdot\,,X)X$ one has
\begin{align*}
 \ip{R_XY}Y&=1-3|a|^2,\\
 \ip{R_XU}Y&=\ip{a'}U+2\ip a{SU},\\
 (R_XU)^{\mathcal V}&=\ip a U a-S'U-S^2U .
\end{align*}
The first equality is the Gray--O'Neill formula. For the others take a Jacobi field $U$ obtained by varying the starting point of the lift in the fiber. Then $\nabla_XU=SU-\ip a U Y$ and $\nabla_XY=a$. Differentiating and using the Jacobi equation gives both identities, since such fields span the vertical space.

Suppose $\sec\ge0$. Put $f=\ip a V$ for the field in the lemma. Applying $R_X\ge0$ to $V+uY$ and completing a square gives, for every real $u$,
\[
 0\le f^2-\ip{S'V}V+2uf'+(1+|a|^2)u^2-|SV-2ua|^2 .
\]
Take $u=-f'/(1+|a|^2)$. Since $|a|^2\le1/3$ and $\ip{SV}V$ is periodic, integration gives
\[
                  \tfrac34\int_0^{2\pi}(f')^2\,\dd t\le\int_0^{2\pi} f^2\,\dd t .
\]
On the other hand $f$ is antiperiodic, so its frequencies are half-integers. The modes of frequency $1/2$ vanish by \eqref{eq:moment}. Hence the right hand side is at most $\tfrac49\int_0^{2\pi}(f')^2\,\dd t$. It follows that $f=0$. Taking $u=0$ and integrating once more gives $SV=0$ and $\sec(X,V)=0$ everywhere along $c$. Finally $\nabla_XV=D_XV-fY=0$. Since $X$ is periodic and $V(t+2\pi)=-V(t)$, both $\R V$ and $\Span\{X,V\}$ descend to the closed lift.
\end{proof}

\subsection{The circle of weight three}\label{sec:weightthree}

\begin{proof}[Proof of Theorem~\ref{th:ric2}]
Write $\xi=\R e\oplus L$, where $e$ is a unit section and $L$ is the complex line associated to the Hopf fibration with weight three. Denote by $\nabla^0$ the sum of the trivial connection and the connection induced on $L$ by the Hopf fibration. We use a one-form $q$ on the base with values in $L$. At $p=xi\bar x$ put $X=xj\bar x$, $Y=xk\bar x$ and, writing $x=z_1+jz_2$ with $z_i\in\mathbb C$, set
\[
 q_X=\bar z_1,\qquad q_Y=i\bar z_1,\qquad z=-\ip pi=1-2|z_1|^2 .
\]
Indeed, on replacing $x$ by $xe^{it}$, the complex coordinate of a fixed tangent vector in the frame $X,Y$ acquires the factor $e^{-2it}$ and $\bar z_1$ acquires $e^{-it}$. This gives precisely weight three. The horizontal lifts of $X,Y$ to the Hopf bundle are $xk/2,-xj/2$. Along a horizontal curve the derivatives of $xj\bar x,xk\bar x$ are normal to the sphere. The derivatives of $\bar z_1$ in the two lifted directions are $-iz_2/2$ and $z_2/2$. Thus $(\nabla^0_Y q)(X)=i(\nabla^0_X q)(X)=(\nabla^0_X q)(Y)$. In particular $\dd^{\nabla^0}q=0$ and, putting $b_X=(\nabla^0_X q)(X)$,
\begin{equation}\label{eq:hopfspin}
 |q_X|^2=(1-z)/2,\qquad |b_X|^2=(1+z)/8,\qquad b_Y=-b_X .
\end{equation}
These identities hold for every oriented orthonormal frame $X,Y$.

For $r$ small define a metric connection $\nabla^r$ on $\xi$ by
\[
 \nabla^r_X e=r q_X,\qquad
 \nabla^r_X v=\nabla^0_Xv-r\ip{q_X}v e\quad(v\in L).
\]
Write its curvature on $X,Y$ as $u\times\cdot$, using the cross product in $\xi$. Since $\dd^{\nabla^0}q=0$, the curvature kills $e$ and $u=(-\lambda+r^2|q_X|^2)e$, where $\lambda=3/2$. Indeed the $i$-component of $\bar x\,\dd x$ has exterior derivative $-1/2$ on the two horizontal lifts, and the commutator of the two added skew endomorphisms acts on $L$ by $r^2|q_X|^2i$. Use the horizontal distribution of $\nabla^r$ on $S(\xi)$ and the unit round metric on the base. At a unit $p'\in\xi_p$, identify a vertical covector with $v\perp p'$ by the Euclidean metric of $\xi_p$. Give the fiber the cometric
\begin{equation}\label{eq:smallfiber}
   t^{-2}|v|^2+B(p'\times v,p'\times v),\qquad
   B=\lambda^2\big(\tfrac12 e^\flat\otimes e^\flat-\tfrac3{16}r^2 z\,\ip{\,}{\,}\big) .
\end{equation}
Here $e^\flat$ and the pairing in $B$ refer to the Euclidean metric of $\xi$. All the metrics in \eqref{eq:smallfiber} are well defined for $t>0$ small. Fix $r$, denote the resulting metric by $g_t$ and let $t\downarrow0$.

For unit vectors $X\in T_pS^2$ and $m\in\xi_p$ put
\begin{equation}\label{eq:limit}
 Q(X,m)=\ip u m^2-\ip{\nabla^r_Xu}m^2+2\big((\nabla^r)^2_{X,X}B\big)(m,m).
\end{equation}
We claim that $\sec_{g_t}\ge-Ct^2$. Let $t_j\downarrow0$ and let $\Pi_j$ be planes with $\sec_{g_{t_j}}(\Pi_j)=O(t_j^2)$. Choose a $g_{t_j}$-orthonormal frame of each $\Pi_j$. Replacing each vertical component $V$ by $t_jV$, pass to a subsequence along which the footpoints and the rescaled frames converge. We keep the same indices. For every such subsequence the limiting plane is mixed, that is, spanned by a horizontal and a vertical vector. If $X,v$ are its horizontal and vertical unit directions in the base and Euclidean metrics, respectively, and $p'$ is the limiting point in the fiber, then
\begin{equation}\label{eq:rescaled}
          \liminf_{j\to\infty}4t_j^{-2}\sec_{g_{t_j}}(\Pi_j)\ \ge\ Q(X,p'\times v).
\end{equation}

To see this, use $X,Y$ also for their horizontal lifts. Write $V=t^{-1}(v+O(t^2))$ for a vertical unit vector and $m=p'\times v$. Along a horizontal geodesic trivialize $\xi$ by $\nabla^r$. The vertical metric in this frame is $t^2(\Id-t^2 B_{p'}+O(t^4))$, where $B_{p'}(v,v)=B(m,m)$. Writing $h$ for this matrix, differentiation on fields obtained by horizontal transport gives $2hS=h'$. Also $2a=[X,Y]^{\mathcal V}=-u\times p'$ by the curvature formula for a connection. The formulas for $R_X$ in the proof of Theorem~\ref{th:twisted} give
\begin{align*}
  \sec(X,Y)&=1+O(t^2),\qquad 2\ip{R_XV}Y=-t\ip{\nabla^r_Xu}m+O(t^3),\\
  4\sec(X,V)&=t^2\big(\ip u m^2+2((\nabla^r)^2_{X,X} B)(m,m)\big)+O(t^4).
\end{align*}
Indeed $D_X$ in this frame is differentiation plus $S$. The vertical sectional curvature is $t^{-2}+O(1)$ by the Gauss equation. Components with three vertical arguments are $O(t)$ by Codazzi, since $S=O(t^2)$ and a vertical unit derivative costs a factor $t^{-1}$. Components with two vertical arguments are bounded. In fact $D$ extends smoothly to $t=0$ in unscaled frames, by the formula for $D_X$ and the fiber Levi-Civita connection of $t^{-2}h$. Thus $\ip{R(X,Y)V}U$ is bounded for vertical unit vectors $V,U$, since it differs from $\ip{R^D(X,Y)V}U$ by terms of order $|a|^2$. The other arrangements follow by polarization of the mixed curvatures and the first Bianchi identity. All estimates are uniform since $t^{-2}h$ is smooth down to $t=0$.

Diagonalizing horizontal projection on the plane, write an orthonormal basis as $\cos\alpha\,X+\sin\alpha\,U$, $\cos\beta\,V+\sin\beta\,Y$, where $U,V$ are orthonormal vertical vectors and $\cos\alpha\cos\beta\ge |\sin\alpha\sin\beta|$. The purely horizontal and vertical bivectors have coefficients $A=\cos\alpha\sin\beta$ and $C=\sin\alpha\cos\beta$. The product of the two mixed coefficients is $AC$ up to sign. The preceding estimates therefore give
\[
 \sec\ge (1+O(t^2))A^2+(t^{-2}+O(1))C^2-O\big(|AC|+t(|A|+|C|)+t^2\big).
\]
Absorbing the mixed terms into the two squares gives $\sec\ge\tfrac12(A^2+t^{-2}C^2)-C_0t^2$. Thus on $\Pi_j$ we have $A=O(t_j)$ and $C=O(t_j^2)$. With $t=t_j$ the larger mixed coefficient tends to one and the other is $O(t^3)$, so the limiting plane is mixed. Up to $o(t^2)$ the only possibly negative contribution besides $\sec(X,V)$ comes from $A^2-tA\ip{\nabla^r_Xu}m$. Its minimum over $A$ is $-t^2\ip{\nabla^r_Xu}m^2/4$. Taking the lower limit along the chosen subsequence proves \eqref{eq:rescaled}.

It remains to add two such estimates. Set $\sigma=\ip e m$. Using $\Hess z=-z g_{S^2}$ and $(\nabla^r)^2_{X,X}e=r b_X-r^2|q_X|^2 e$ in \eqref{eq:limit} gives
\[
 \lambda^{-2}Q(X,m)=(\sigma+r\ip{b_X}m)^2
 +r^2\big(\ip{q_X}m^2-\ip{b_X}m^2+3z/8\big)+O(r^2\sigma^2+|r|^3).
\]
Both $Q(X,m)+Q(Y,m)$ and $Q(X,m)+Q(X,n)$, for $m,n$ orthonormal in $\xi_p$, are positive for all sufficiently small $r\ne0$. Otherwise, along a sequence $r\to0$ each square would be $O(r^2)$, so the limiting $m$, and $n$ when present, belong to $L$. By \eqref{eq:hopfspin} the sums of the coefficients in parentheses at the limit are bounded below, respectively, by
\[
 \frac{1-z}{2}-\frac{1+z}{4}+\frac{3z}{4}=\frac14,
 \qquad
 \frac{1-z}{2}-\frac{1+z}{8}+\frac{3z}{4}=\frac{3+z}{8}\ge\frac14 .
\]
This is a contradiction.

Fix such an $r$. Suppose there are $t_j\downarrow0$ and $g_{t_j}$-orthonormal triples for which the sum of the two sectional curvatures is nonpositive. By the lower bound each curvature is $O(t_j^2)$. Pass to a single subsequence along which the footpoints and all three rescaled vectors converge. Both limiting planes are mixed and \eqref{eq:rescaled} holds for both along this subsequence. Their common line is either vertical or horizontal, since a vector with both components nonzero belongs to just one mixed plane. For a common vertical line the two horizontal directions are orthogonal. For a common horizontal line the two vectors $p'\times v$ are orthogonal. Either case contradicts \eqref{eq:rescaled} and the positivity of the corresponding sum.
\end{proof}

The distinction between the curvature conditions can be seen directly in this metric. Take $z=-1$, $p'=e$ and $v=q_X$. Then $m\perp q_X,e$ and the formula for the mixed curvature gives $4\sec(X,V)=-3\lambda^2 r^2t^2/8+O(t^4)$. Thus this plane has negative curvature for fixed $r\ne0$ and small $t>0$.

\section{Both projections on \texorpdfstring{$S^2\times S^2$}{S2 x S2}}\label{sec:both}

We now work on $S^2\times S^2$. For a covector $v=(v_1,v_2)$ at $(p_1,p_2)$ put $X=p_1\times v_1$, $Y=p_2\times v_2$, $Z=X+Y$. Following Fang and Wu \cite{FW} take $A=\operatorname{diag}(1,0,-1)$, $w=(1,1,1)$ and $d=(2,-1,2)$. The parameter $s$ varies the metric on the acting group, and $t$ varies the metric on the product with $s$ fixed. Writing $h_s$ for the metric at $t=0$, set
\begin{align}
 h_s^*(v)&=|v_1|^2+|v_2|^2+Z\cdot(\Id+sA)Z,\notag\\
 h_{s,t,\eps}^*(v)&=h_s^*(v)-2st(p_2\cdot X)(w\cdot Y)\notag\\
 &\quad +\eps t^2\big[Z\cdot(A_1X+A_2Y)-(d\cdot X)(d\cdot Y)\big].\label{formula}
\end{align}
For $A_1=A_2=0$ the restriction to covectors from either sphere is
\begin{equation}\label{base}
 b_s^*(v_i)=2|v_i|^2+s(p_i\times v_i)\cdot A(p_i\times v_i).
\end{equation}
For general $A_1,A_2$ the same restrictions give \eqref{eq:prescribe}. Positivity of the cometric for small parameters is uniform on bounded sets of matrices. Replacing $(p_1,v_1)$ by $(-p_1,-v_1)$ leaves $X,Y,Z$ unchanged and gives the asserted descent. This free involution distinguishes our metrics, even up to homothety, from those in \cite[Theorem~1.3]{DHL22}, whose only possible nonidentity isometry has fixed points. For other deformations of products of spheres see \cite{DHL33,Wulle}.

For $A_1=A_2=0$ the difference $\tfrac12 Q_{-s,-t}-h_{s,t,\eps}^*$, with $Q$ as in \cite[(2.2)]{LLZ}, equals
\[
 t^2\big(2s^2(w\cdot X)(w\cdot Y)+(\eps-1/192)(d\cdot X)(d\cdot Y)\big).
\]
The second order term in \eqref{formula} is chosen so that the curvature variation on a flat is independent of $A_1,A_2$.

\subsection{The flat planes of \texorpdfstring{$h_s$}{hs}}

We recall the description of the flats due to M\"uter \cite{Muter} for $s=0$ and Fang and Wu \cite[Lemmas~1.1--1.2]{FW} for small $s$, see also \cite{Bettiol,Ziller}.

\begin{proposition}\label{zeros}
For small $|s|$ the curvature of $h_s$ is nonnegative. Its flat covector planes have the form
\begin{equation}\label{marks}
 \Span\{\xi_1,\xi_2\},\qquad
 \xi_1=(\nu\times p_1,0),\quad\xi_2=(0,\nu\times p_2),\quad
 |\nu|=1,\quad\nu\perp p_1,p_2.
\end{equation}
They form a compact four-dimensional submanifold $\mathcal Z$ with positive definite normal Hessian. The duals of $\xi_1,\xi_2$ are parallel coordinate fields on an immersed totally geodesic flat. In the corresponding coordinates $a,b$ the normal $\nu$ depends only on $a+b$ and satisfies
\begin{equation}\label{motion}
          \frac{\dd\nu}{\dd(a+b)}=sW(\nu),\qquad W(\nu)=(A\nu)\times\nu .
\end{equation}
The squared area of the coordinate frame is $3+2s\,\nu\cdot A\nu$.
\end{proposition}

\begin{proof}
Identify $\mathfrak{so}(3)$ with $\R^3$ by $\widehat u z=u\times z$. Put $\Lambda=\Id+sA$ and give $\SO(3)$ the left invariant metric with matrix $\Lambda^{-1}$ at the identity. For the quotient
\[
 (p_1,p_2,Q)\longmapsto(Q^{-1}p_1,Q^{-1}p_2)
\]
of the product of the unit spheres and this group, the pullback of $v$ at $Q=\Id$ is $(v_1,v_2,-Z)$. Its squared length is $h_s^*(v)$ and its dual is $(v_1,v_2,-\Lambda Z)$. For a frame of covectors $(U_i,V_i)$ put $M_i=p_1\times U_i+p_2\times V_i$. The group has positive curvature for small $|s|$, whence
\begin{equation}\label{cost}
 N_{h_s}\ge |U_1\times U_2|^2+|V_1\times V_2|^2+c_s|M_1\times M_2|^2 ,
\end{equation}
where $c_s$ stays bounded away from zero and $c_0=1/4$. If $N_{h_s}=0$, each projection of the covector plane has rank one. In a basis adapted to these two lines the last product forces their angular momenta to be parallel, giving \eqref{marks}.

Conversely, start with a common normal $\nu_0$ and let $Q$ be the group geodesic from the identity with initial velocity $-\Lambda\nu_0$. Consider
\[
 (a,b)\longmapsto
 (e^{a\widehat{\nu_0}}p_1,e^{b\widehat{\nu_0}}p_2,Q(a+b)).
\]
The inner product of $Q'$ with the Killing field $\widehat uQ$ is constant and equals $-u\cdot\nu_0$. This cancels the contribution of the sphere for either coordinate field. Hence every straight line is a horizontal geodesic. Its projection is geodesic, giving the asserted totally geodesic flat by polarization. Writing $\widehat\omega=Q^{-1}Q'$, conservation of the same inner product gives $Q\Lambda^{-1}\omega=-\nu_0$. Thus $\nu=Q^{-1}\nu_0$ satisfies \eqref{motion}. Translating the lifts back to the identity identifies the projected fields with the duals of \eqref{marks}. Their Gram matrix has diagonal $1+\nu\cdot\Lambda\nu$ and off-diagonal $\nu\cdot\Lambda\nu$.

Finally $\mathcal Z$ is the torus bundle of $(p_1,p_2,[\nu])$ with $p_i\perp\nu$ over $\RP^2$. We recover $[\nu]$ smoothly as $[p_1\times v_1]$ from any local section of the plane with $v_1\ne0$, including at $p_1=\pm p_2$. In the kernel of the Hessian, \eqref{cost} implies $U_1\times\dot U_2=\dot V_1\times V_2=0$ at \eqref{marks}. A change of basis therefore keeps the two covectors supported in their respective factors and normalized to first order. The remaining differential is $\nu\times(\dot M_2-\dot M_1)$, which vanishes precisely for $\dot M_1=\dot M_2$. This is tangency to $\mathcal Z$.
\end{proof}

\subsection{Variation along a flat}

Separate the two perturbations in \eqref{formula} by considering
\begin{equation}\label{family}
 h_s^*(v)-2\lambda(p_2\cdot X)(w\cdot Y)
  +\lambda\theta\big[Z\cdot(A_1X+A_2Y)-(d\cdot X)(d\cdot Y)\big].
\end{equation}
At the end we set $\lambda=st$, $\theta=\eps t/s$. For $\sigma=(p_1,p_2,[\nu])\in\mathcal Z$ denote the minimum on its normal disk by $k_\sigma(s,\theta,\lambda)$. Lemma~\ref{lem:reduce} applies uniformly for $|\theta|\le1$, small $s,\lambda$ and bounded $A_i$. Choose $\nu$ locally and put $\chi=w\cdot\nu$, $\psi=d\cdot\nu$.

A dot denotes differentiation at $\lambda=0$. By stationarity we can keep the point and tangent plane fixed. The initial flat is totally geodesic with parallel coordinates, so the linearization of the Gauss equation gives
\begin{equation}\label{linear}
 \dot N=\partial_a\partial_b\dot h_{ab}
       -\tfrac12(\partial_b^2\dot h_{aa}+\partial_a^2\dot h_{bb}).
\end{equation}
The entries of $\dot h$ on the flat depend only on $\nu$, since $p_2\cdot\nu=0$. Both derivatives therefore act as $sW$. Only the variation of the squared length of $\partial_a-\partial_b$ enters \eqref{linear}. This variation is the negative of the variation of \eqref{family} evaluated on $\xi_1-\xi_2$, for which $X=\nu$, $Y=-\nu$, $Z=0$. It equals $-\theta\psi^2$, independently of $A_1,A_2$. Thus
\begin{equation}\label{taylor}
 k_\sigma(s,\theta,\lambda)=
 \lambda\theta s^2\frac{W^2(\psi^2)}{2(3+2s\,\nu\cdot A\nu)}
 +\lambda^2P_\sigma(s,\theta)+O(|\lambda|^3).
\end{equation}
Now $W=(\nu_2\nu_3,-2\nu_1\nu_3,\nu_1\nu_2)$ and $W\psi=\chi^2-1$. In particular
\begin{equation}\label{axis}
       \tfrac12W^2(\psi^2)=(1-\chi^2)^2+2\psi\chi W\chi
\end{equation}
equals one on the entire equator $\chi=0$.

\begin{lemma}\label{equator}
If $\chi=0$, then $P_\sigma(0,0)=\partial_sP_\sigma(0,0)=\partial_\theta P_\sigma(0,0)=0$.
\end{lemma}

\begin{proof}
Fix small $\lambda$ and set $s=\theta=0$. Simultaneous reflection in $\nu^\perp$ reverses both $p_2\cdot X$ and $w\cdot Y$, so is an isometry. On its fixed torus $T_0=(S^2\cap\nu^\perp)^2$ both linear forms vanish on the angular covectors. Their polarized product therefore vanishes with one angular argument. The duals of \eqref{marks} are unchanged and $T_0$ remains flat. The reflection fixes the disk minimizer pointwise, so this minimizer belongs to $\mathcal Z$ and is the center.

On the unchanged parallel frame the variations in $s,\theta$ are constant along $T_0$, even for general $A_i$. By \eqref{linear} they give zero curvature variation. Motion inside the disk contributes nothing by stationarity, and passage between tangent and covector planes contributes nothing since $R(U,V)$ annihilates the tangent plane of a totally geodesic flat for tangent $U,V$. Thus $k_\sigma(0,0,\lambda)$ and its $s,\theta$ derivatives vanish. Taking the coefficient of $\lambda^2$ gives the assertion.
\end{proof}

\subsection{The second variation}\label{bend}

\begin{lemma}\label{gain}
For every flat plane $\sigma$ of $h_0$ one has $P_\sigma(0,0)\ge\chi^2/12$.
\end{lemma}

\begin{proof}
Regard $\lambda w$ as a vector parameter in \eqref{family}, with $s=\theta=0$. The coefficient is quadratic in $w$ and vanishes on $\nu^\perp$ by Lemma~\ref{equator}. Reflection in $\nu^\perp$ replaces $w$ by its reflection, so there are no mixed terms. It suffices to take $w=\nu$. We may also assume $p_1\ne\pm p_2$, by continuity. In this case $[\nu]=[p_1\times p_2]$, and $\mathcal Z$ projects locally diffeomorphically to the product. Thus in \eqref{eq:min} we can prescribe the motion of the point and vary only the plane.

Let $u,v$ be the heights on the two spheres with respect to $\nu$ and $\alpha,\beta$ the respective longitudes. The momenta of $\dd\alpha,\dd\beta$ are $X_\alpha=(\nu-up_1)/(1-u^2)$ and $Y_\beta=(\nu-vp_2)/(1-v^2)$. Choose $\zeta$ near zero with $\zeta/(1-\zeta^2)=-\lambda$ and put $c=1-\zeta^2$. Move the point along its meridians to the torus $u=0$, $v=\zeta$. On this torus $X_\alpha=\nu$ and $Y_\beta-\lambda p_2=\nu/c$. Consequently, $E_1=\nabla\alpha$, $E_2=\nabla\beta$ are tangent to the torus. Their Gram matrix $G$ and its differential are
\[
 G=\begin{pmatrix}2&1/c\\1/c&2/c\end{pmatrix},\qquad
 \dd G=-\lambda\begin{pmatrix}0&1\\1&4/c\end{pmatrix}\dd v .
\]
Indeed $G_{12}=X_\alpha\cdot(Y_\beta-\lambda p_2)$ equals $1/c$ for $v=\zeta$ and $1-\lambda v$ for $u=0$. The fields $E_i$ commute on the torus, having constant angular components. Being gradients they satisfy $2\nabla_{E_i}E_j=\nabla G_{ij}$ there. The induced metric is flat, so the Gauss equation gives $N=\lambda^2|\nabla v|^2/4=\lambda^2c/2$.

For a moving plane, write the frame as $E_i+\lambda L_i$ with $L_i$ normal to the torus. Differentiating the preceding formula for $\nabla_{E_i}E_j$ along the torus gives
\[
 R(E_1,E_2)E_2=\tfrac\lambda2(\nabla_{E_2}-\tfrac4c\nabla_{E_1})\nabla v,
 \qquad R(E_2,E_1)E_1=\tfrac\lambda2\nabla_{E_1}\nabla v .
\]
If $Y_L,Z_L$ are the momenta in \eqref{formula} of the $h_0$-dual of $L$, the second component of the $h_0$-geodesic with velocity $L$ is $e^{t\widehat Z_L}e^{t\widehat Y_L}p_2$. Differentiating the height twice at the initial point gives $\Hess v(L,L)=(\nu\cdot(Z_L+2Y_L))(Z_L\cdot p_2)$. At $\lambda=0$ the pairs $(Z_L,Y_L)$ for $E_1,E_2$ are $(\nu,0),(\nu,\nu)$. Polarization therefore gives $\Hess v(E_1,L)=Z_L\cdot p_2/2$ and $\Hess v(E_2,L)=3Z_L\cdot p_2/2$.

Put $Z=Z_{L_2(0)-L_1(0)}$. The term linear in the $L_i$ in the coefficient of $\lambda^2$ in $N$ is, by the last two formulas, $Z\cdot p_2/2$. The term quadratic in the $L_i$ is computed at $\lambda=0$. The group contribution alone in \eqref{cost} is $|\nu\times Z|^2/4$, and $Z\perp\nu$ by normality. Hence the coefficient is at least
\[
             \tfrac12+\tfrac12 Z\cdot p_2+\tfrac14|Z|^2
             =\tfrac14+\tfrac14|Z+p_2|^2 .
\]
Division by the initial squared area three proves the lemma.
\end{proof}

We can also read off the exact coefficient from \cite{LLZ}. With $\theta=0$ and $\lambda=st$, $P_\sigma(0,0)$ is the coefficient of $s^2t^2$ in \eqref{taylor}. Accordingly we set $d=0$ in \cite[(2.2), (2.7) and (2.9)]{LLZ}. By the comparison following \eqref{base}, the difference between $\tfrac12 Q_{-s,-t}$ so obtained and \eqref{family} is $2s^2t^2(w\cdot X)(w\cdot Y)$. Since the first derivatives in $t$ agree, only the linearized curvature of the difference of the quadratic terms enters \eqref{eq:min}. This vanishes by \eqref{linear}, since $(w\cdot X)(w\cdot Y)$ has constant entries on the flat at $s=0$. By \cite[Lemma~2.3]{LLZ} the term $E_0$ in their (2.9) also gives zero variation.

Put $z=p_1\cdot p_2$. The first antipodal map replaces $z$ by $-z$, so \cite[(2.6) and Proposition~2.1]{LLZ} give
\[
 \beta(z)=\frac{11-z}{24(4+z)},\qquad
 P_\sigma(0,0)=\frac{\chi^2}{2}\big(\beta(z)+\beta(-z)\big)
 =\frac{\chi^2(44+z^2)}{24(16-z^2)} .
\]
The factor $1/2$ comes from halving the cometric, which halves sectional curvature.

\begin{proof}[Proof of Theorem~\ref{thm}]
Set $\lambda=st$, $\theta=\eps t/s$. Then $|\theta|\le\eps$, $|\lambda|\le\eps^2$ and $\lambda\theta=\eps t^2$. Dividing \eqref{taylor} by $s^2t^2$ gives
\[
 \frac{k_\sigma(s,\theta,st)}{s^2t^2}
 =P_\sigma(s,\theta)+\eps\frac{W^2(\psi^2)}{2(3+2s\,\nu\cdot A\nu)}+O(\eps^2).
\]
By \eqref{axis} the factor multiplying $\eps$ is $1/3+O(|\chi|+s)$. Both first derivatives of $P_\sigma$ at $(0,0)$ vanish on $\chi=0$ by Lemma~\ref{equator}. Since $\chi$ is locally a transverse coordinate there, the derivatives are $O(|\chi|)$. Therefore
\[
 \frac{k_\sigma(s,\theta,st)}{s^2t^2}
 =\frac{\eps}{3}+P_\sigma(0,0)+O(\eps|\chi|+\eps^2)
 \ge \frac{\eps}{3}-C\eps^2
\]
by Lemma~\ref{gain} and completion of the square. On the equator, the equality gives the matching upper bound. All estimates are uniform by compactness. Taking the minimum over $\mathcal Z$ proves \eqref{fixedbase}. The quotient has the same least curvature by local isometry. The assertion on $b_s$ follows from \eqref{eq:area} below.
\end{proof}

\subsection{Holonomy of the two projections}\label{sec:fourhol}

\begin{proof}[Proof of Corollary~\ref{cor:twohol}]
Put $B=\Id+sA+\tfrac12\eps t^2(A_1+A_2-d\otimes d)$. By \eqref{formula}, for a covector on the second base with momentum $Y$, the fiber component of the horizontal lift of its base dual is
\[
                 \big(BY-st(w\cdot Y)p_2\big)\times p_1.
\]
This is a rotation field. For a covector on the first base with momentum $X$, the corresponding field on the fiber $q=p_2$ is
\begin{equation}\label{eq:nonlinear}
                  (BX)\times q-st(q\cdot X)R(q),\qquad R(q)=w\times q .
\end{equation}

At a fixed base point, take the closed linear span, in the smooth topology, of velocities at the identity of smooth families of holonomy maps. For commuting coordinate fields $U,V$ it contains the vertical bracket $F=[U^h,V^h]$ of their horizontal lifts and all $\operatorname{ad}_{U^h}^m F$. Indeed, the mixed derivative of transport around a coordinate rectangle at zero side lengths is $F$ up to sign. It is the limit of the first derivative divided by the other side length. Transporting such fields back along the flow of $U$ and differentiating gives the successive brackets.

For both projections at $s=t=0$, the angular velocity of the lift of $U$ is $p\times U/2$. In oriented normal coordinates on the base, orthonormal for the unit sphere at $p$, the rotation axes of $F,[U^h, F],[V^h, F]$ are $3p/4,3U/8,3V/8$. Indeed the curvature axis is $U\times V-(p\times U)\times(p\times V)/4$. These fields span the tangent space at every fiber point. This persists for small parameters by compactness. Evaluation of actual velocities thus has rank two everywhere. The orbits are open, hence the action is transitive. For the second projection, the three rotation axes remain independent, giving all of $\SO(3)$.

For the first projection, take $p=w/|w|$, and commuting local fields whose base duals have momenta $e_1,e_2$ at $p$ in an oriented orthonormal basis $e_1,e_2,p$. Write $x=q\cdot e_1$, $y=q\cdot e_2$. In a bracket of length $k$, the terms of degree $k+1$ in $q$ can only come from the quadratic terms of \eqref{eq:nonlinear}, since differentiation in the base does not increase degree. Up to nonzero constants for $st\ne0$, these terms are the brackets of $xR,yR$. As $Rx=-|w|y$ and $Ry=|w|x$, the highest terms of $F,[U^h,F],\ldots$ are successively
\[
 (x^2+y^2)R,\quad y(x^2+y^2)R,\quad (x^2+y^2)^2R,\quad y(x^2+y^2)^2R,\ldots .
\]
Their first two components depend only on $x$ and $ y$, which range over a disk. None of these highest terms can be represented on the sphere by lower degree polynomials. Indeed, averaging over the two signs of $q\cdot p$ would give such a representation on the disk. The closed span is therefore infinite dimensional. Products of curves with independent velocities give smooth families of arbitrarily large dimension.

If holonomy derivatives were uniformly bounded, the closure of the linear isotropy at a fiber point would be compact, since the same bound applies to inverses. Averaging an inner product there and transporting it by holonomy gives an invariant metric on the fiber. It is smooth in the local sections of evaluation given by the rank-two assertion. This contradicts finite dimensionality of the space of Killing fields. For the second projection, all derivatives are bounded since transport is by rotations.
\end{proof}

\section{The fibers and the metrics on the bases}\label{applications}

For $f(p)=p\cdot Ap=p_1^2-p_3^2$, where the subscripts now denote Euclidean coordinates, we have
\begin{equation}\label{eq:area}
 \area(S^2,b_s)=2\pi\big(1+s^2/15+O(s^4)\big),\qquad
 K_{b_s}(p)=2+4sf(p)+O(s^2).
\end{equation}
In particular $\min K_{b_s}/\max K_{b_s}=1-4s+O(s^2)$ as $s\downarrow0$. Indeed, let $A_T$ be the restriction of the quadratic form of $A$ to $p^\perp$, with the unit round metric $2b_0$. Conjugation by the quarter turn $v\mapsto p\times v$ takes a symmetric two-by-two matrix to its adjugate. Thus \eqref{base} gives
\[
 b_s=\frac{4b_0+s A_T}{4-2sf-s^2p_2^2},\qquad
 \dd A_{b_s}=\frac{\dd A_{2b_0}}{\sqrt{4-2sf-s^2p_2^2}} .
\]
The area is even by interchanging the first and third coordinates. The round averages of $ p_2^2$ and $ f^2$ are $ 1/3$ and $4/15$, yielding the expansion. We take $\Hess f$ and $\Delta f$ with respect to the unit round metric $2b_0$. Since $\Hess f=2A_T-4fb_0$ we have $2b_s=2b_0+s(2fb_0+\Hess f/4)+O(s^2)$. The Hessian term is a Lie derivative and contributes nothing to the variation of constant curvature. The conformal term contributes $-f-\Delta f/2=2f$, since $\Delta f=-6f$. Scaling back gives \eqref{eq:area}.

In \eqref{formula} take $A_1=0$ and $A_2=d\otimes d$. The terms of order $t^2$ reduce to $\eps t^2(d\cdot Y)^2$. The first base is unchanged while the area element of the second becomes
\[
             (1+\eps t^2|d\times p|_{b_s}^2)^{-1/2}\dd A_{b_s}.
\]
For $\eps t^2>0$ the area element is unchanged at $p=\pm d/3$, where $d\times p=0$, and is smaller elsewhere. Thus the total area decreases strictly. We also record a choice with numerical coefficients in the normalization of \cite{LP2}.

\begin{proposition}\label{vertical}
The cometric
\[
 2h_s^*(v)+36st(p_2\cdot X)(w\cdot Y)+t^2(d\cdot Y)^2
\]
gives Riemannian submersions onto the spheres with cometrics $2b_s^*$ and $2b_s^*(v_2)+t^2(d\cdot Y)^2$. For some $s_0,c>0$ the least sectional curvature of the total space is at least $s^2t^2/32$ if $0<|s|<s_0$ and $0<|t|\le c|s|$.
\end{proposition}

\begin{proof}
Dividing by two gives \eqref{family} with the above matrices, $\lambda=-9st$, $\theta=-t/(18s)$. Restoring the factor of two doubles the sectional curvature. By \eqref{taylor} the minimum on each disk divided by $s^2t^2$ is
\[
 162P_\sigma(0,0)+\tfrac16 W^2(\psi^2)+O\big(|s|+|t/s|\big).
\]
By \eqref{axis}, Lemma~\ref{gain}, $|\psi|\le3$ and $|W\chi|\le\sqrt3$, the sum of the first two terms is at least
\[
 \tfrac{27}{2}\chi^2+\tfrac13(1-\chi^2)^2-2\sqrt3|\chi|
 \ge (2\sqrt3|\chi|-1/2)^2+1/12.
\]
The assertion follows for sufficiently small $s_0,c$. The base cometrics follow from \eqref{pull}.
\end{proof}

Taking $t=s^2$ gives a polynomial cometric with least curvature at least $s^6/32$. In Theorem~\ref{thm} with $A_1=A_2=0$, $t=s$ with fixed $\eps>0$ gives a quadratic cometric with least curvature $s^4(\eps/3+O(\eps^2))$ for $0<s\le\eps\le\eps_0$. Putting also $\eps=s$ gives a cubic cometric with integer coefficients and least curvature $s^5/3+O(s^6)$.

\begin{proof}[Proof of Corollary~\ref{cor:fibers}]
We first work with the initial metrics. In all cases, horizontal transport preserves the fibers' round volume. Let $f$ denote the density of the induced fiber volume relative to round volume and $H$ the trace of the second fundamental form of a fiber. For the horizontal lift $U$ of $W$ on the base we then have
\begin{equation}\label{eq:density}
 b(\dd\pi H,W)=-U(\log f).
\end{equation}
Indeed, the logarithmic derivative of the fiber volume in a vertical orthonormal frame $E_j$ is $\sum_j\ip{\nabla_{E_j}U}{E_j}=-\ip H U$. For the first projection, write the cometric in round coordinates as $P(v_1,v_1)+2\ip{Lv_1}{v_2}+Q(v_2,v_2)$. Minimizing over $v_1$ gives the cometric $Q-LP^{-1}L^T$ of the induced fiber metric.

For $g_0$ on $S^6\times S^7$ the lift in \eqref{eq:transport} acts by rotations on the second sphere. Along $p(s)=i\cos s+k\sin s$ its lift through $(i,1)$ has $x(s)=\exp(-(2+\delta)js/8)$, since $p\dot p=-j$ and $p,\dot p\perp\Span\{1,j\}$. Compare $s=0$ and $s=4\pi/(2+\delta)$, where $x=1$ and $-j$, respectively.

Use the cometric $q_0$ and denote the corresponding matrix $Q-LP^{-1}L^T$ by $D_x$, so that $f$ is proportional to $(\det D_x)^{-1/2}$. At $x=1$ the map $L$ sends $W$ to $(2+\delta)pW$. Thus $D_1$ has eigenvalue $40$ on $\R p$ and $\alpha=2+2\delta-(2+\delta)^2/8$ on its orthogonal complement in $T_1S^7$. At the other endpoint $D_{-j}=D_j$ by antipodal symmetry. As $p\perp j$, \eqref{eq:q0} gives
\[
 \begin{array}{c|cccc}
        &\R(pj)&\R 1&\R p&\HH^\perp\\ \hline
 q_0(0,v_2),\ |v_2|=1 &44&2+2\delta&6+2\delta&6+2\delta\\
 D_j&44&\alpha&\alpha-\delta&\alpha+(5-\delta)/2 .
 \end{array}
\]
Indeed $L(W)=8T_W^{(0)}(j)$ equals $-(2+\delta)1$ for $W=-pj$, $-(6+\delta)p$ for $W=j$ and $(4+\delta)p(Wj)$ for $W\in\HH^\perp$, using $(pW)j=-p(Wj)$ in the last case. Hence
\[
          \frac{\det D_{-j}}{\det D_1}\ge\frac{44(\alpha-\delta)}{40\alpha}>1,
\]
since $\alpha>11\delta$. On the quaternionic product we omit the last column and have equality in the first estimate. Thus in both cases \eqref{eq:density} gives a point with $H\ne0$. This persists for small $r$ and holds on every fiber by transitivity on the base. At $(p,1)$ the isotropy fixes no nonzero base vector, so $H=0$ there for every $r$.

For the first projection of $S^2\times S^2$ at $s=t=0$, put $z=p_1\cdot p_2$. Then
\[
 U=\big(W,\tfrac12(p_1\times W)\times p_2\big),\qquad U(z)=\tfrac12 W\cdot p_2 .
\]
Transport again acts by rotations. The cometric of the induced fiber metric is
\[
 2|v_2|^2-\tfrac12|p_1\times Y|^2
 =\tfrac32|v_2|^2+\tfrac12\big((p_1\times p_2)\cdot v_2\big)^2 .
\]
Thus $f=2/\sqrt{3(4-z^2)}$ and, as $b_0$ is half the unit metric, \eqref{eq:density} gives
\[
              \dd\pi_1 H=-\frac{z}{4-z^2}(p_2-zp_1).
\]
For any unit $u\perp p_1$ the values at $p_2=(p_1\pm u)/\sqrt2$ are $\mp u/7$. At $p_2=\pm p_1$ the vertical derivative is $\mp\Id/3$. The zeros persist by the implicit function theorem and the nonzero values by continuity, uniformly by compactness. Interchanging the factors at $s=t=0$ gives the same conclusion for $\pi_2$. These assertions pass to the quotients by local isometry. For a Riemannian submersion from a closed positively curved four-manifold onto a surface, Chen \cite[Theorem~1.3]{Chen} rules out a basic $H$. Our calculation shows that $\dd\pi H$ is nonconstant on every fiber, even for the initial metric.
\end{proof}

\begin{proposition}\label{prop:paths}
Let $P_1,P_2$ be closed manifolds of positive dimension and $g$ any positively curved metric on $P_1\times P_2$ for which one or both projections are Riemannian submersions. The realizable base metrics, or pairs of base metrics, form a $C^2$-open set. There is a short path of positively curved metrics starting at $g$ and preserving the prescribed bases. No two members of the path are homothetic up to diffeomorphism.
\end{proposition}

\begin{proof}
As in the proof of \cite[Corollary~2.4]{LLZ}, replace the diagonal blocks of $g^*$ corresponding to the prescribed factors by the new base cometrics, keeping the other pairings fixed. This proves openness by \eqref{pull}. To keep the bases fixed, let $h$ be the product of the base metrics, with any metric chosen on an unspecified factor. Put $g_u^*=(1-u)g^*+uh^*$, $0\le u\le1$.

Let $m=\dim(P_1\times P_2)$ and $K_u=\operatorname{Vol}(g_u)^{2/m}\sec_{g_u}$. Give the bundle of tangent two-planes the probability measure $\mu_u$ obtained from normalized volume and invariant probability on the Grassmannians. For $a>0$ the integral $I(u)=\int\exp(-aK_u)\,\dd\mu_u$ is invariant under scaling and pullback by diffeomorphisms. It is real analytic in $u$. Indeed the positive square root of the relative metric identifies orthonormal frames, making the integrand and density analytic in $u$ locally uniformly on a fixed compact bundle.

Write $c=\min K_0>0$. Since $K_1$ vanishes on mixed planes, for large $a$ we have
\[
 I(1)\ge e^{-ac/2}\mu_1\{K_1<c/2\}>e^{-ac}\ge I(0).
\]
The first nonconstant Taylor term at zero makes $I$ strictly monotone on a short interval $[0,u_0]$ on which $g_u$ is still positively curved.
\end{proof}

For our families the curvature estimates \eqref{eq:bound} and \eqref{fixedbase} give the following radii for the $C^2$ neighborhoods.

\begin{corollary}\label{open}
For some $c>0$ and small nonzero $r$, Theorem~\ref{th:main} and Corollary~\ref{cor:quaternion} allow any smooth base metric within $cr^2$ of the respective unit round metric in $C^2$. For $0<|t|\le s\le\eps\le\eps_0$ the two projections of $S^2\times S^2$ realize every smooth pair $(b^{(1)},b^{(2)})$ with
\[
 \|b^{(1)}-b_s\|_{C^2}+\|b^{(2)}-b_s\|_{C^2}<c\eps s^2t^2 .
\]
The same holds about the pairs in \eqref{eq:prescribe} for bounded $A_i$, and on the respective quotients with their induced bases. For every such choice there is a path as in Proposition~\ref{prop:paths}.
\end{corollary}

\begin{proof}
Sectional curvature depends smoothly on the two-jet of the cometric and on the plane. On our compact families, the change in curvature under the replacement in Proposition~\ref{prop:paths} is bounded by a uniform constant times the $C^2$ change of the bases, measured in the unit round metrics. Now apply \eqref{eq:bound} and \eqref{fixedbase}.
\end{proof}

\appendix
\section{The initial homogeneous metric}\label{app:columns}

\begin{proof}[Proof of Lemma~\ref{lem:columns}]
For two velocities $(b+ti,c-t)$ and $(b'+si,c'-s)$ at $(1,i)$ put $U=b\wedge b'$, $W=c\wedge c'$ and $z=\ip b{c'}-\ip{b'}c$. For $d>0$ write
\[
 h_d(u,v)=\frac{(u-v)^2}{4d}+\frac{u+v}{2}-\frac{3d}{4}.
\]
We claim that the curvature numerator is
\begin{align}
 N&=\alpha|U|^2+\beta|W|^2+
 \left(\alpha+\beta-\frac{(\alpha-\beta)^2}{\gamma}\right)\ip U W\notag\\
 &\quad+h_\gamma(\alpha,\beta)z^2+h_\beta(\alpha,\gamma)|sb-tb'|^2
             +h_\alpha(\beta,\gamma)|sc-tc'|^2 .\label{eq:stiefel}
\end{align}
Indeed represent the velocities by $P=1\wedge b+i\wedge c+t\,1\wedge i$ and the analogous $P'$ in $\mathfrak{so}(8)$. On the orthogonal complement $\mathfrak m$ of the isotropy algebra for the bivector inner product, the metric endomorphism $T$ multiplies these summands by $\alpha,\beta,\gamma$, respectively. With $L(P,P')=\tfrac12([P,TP']-[TP,P'])_{\mathfrak m}$, P\"uttmann's formula \cite{Puttmann} reads
\begin{align*}
 N&=\tfrac12\ip{[TP,P']+[P,TP']}{[P,P']}-\tfrac34|[P,P']_{\mathfrak m}|_T^2\\
 &\quad+|L(P,P')|_{T^{-1}}^2-\ip{L(P,P)}{L(P',P')}_{T^{-1}} .
\end{align*}
The isotropy component of $[P,P']$ is $U+W$ and the tangent components are $sc-tc'$, $tb'-sb$, $z$. For the last two terms use
\begin{align*}
 (\ip b{c'}+\ip{b'}c)^2-4\ip b c\ip{b'}{c'}&=z^2-4\ip U W,\\
 |sb+tb'|^2-4st\ip b{b'}&=|sb-tb'|^2
\end{align*}
and the same identity for $c,c'$. This proves \eqref{eq:stiefel}.

The determinant of the quadratic form in $U, W$ is
\[
 \frac{(\alpha-\beta)^2}{4\gamma^2}
       \big(4\alpha\beta-(\alpha+\beta-\gamma)^2\big).
\]
By \eqref{eq:weights}, the factor in parentheses exceeds $1/25$, and each of the three $h$'s exceeds $10^{-4}$. Thus the first line in \eqref{eq:stiefel} is positive definite, whereas equal weights would give $\alpha|U+W|^2$.

For a flat plane, $sb=tb'$ and $sc=tc'$ imply $s=t=0$ by independence. Both column projections have rank one since $U=W=0$, and $z=0$ gives a basis $(b,0),(0,c')$ with $b,c'$ orthonormal. At this basis the differentials of the five quantities in \eqref{eq:stiefel} are
\[
 b\wedge\dot b',\quad\dot c\wedge c',\quad
 \ip{\dot b}{c'}+\ip b{\dot c'},\quad \dot s b,\quad -\dot t c'.
\]
In their common kernel $\dot s=\dot t=0$ and a change of basis removes $\dot b',\dot c$ and normalizes $b,c'$. The remaining equation is the linearization of $\ip b{c'}=0$. Homogeneity now gives the normal Hessian assertion.
\end{proof}

\section{The two functions of the angle}\label{sec:angular}

We give the calculation used in Lemma~\ref{lem:orbit-angle}. It involves only the quaternionic cometric \eqref{eq:slice} plus $rB_{\HH}$. The finite verification below uses only rational arithmetic.

At $(i,x_0)$ in \eqref{eq:centers} the angular covectors are $(j,0),(0,kx_0)$. Their squared areas for $q_0$ are
\[
 \Delta_{\mathcal A}=8(6+2\delta)-(6+\delta)^2,\qquad
 \Delta_{\mathcal B}=8(2+2\delta)-(2+\delta)^2 .
\]
Take coordinates $(\alpha,\beta,\eta_1,\eta_2,\eta_3)$ given by
\[
 p=\sqrt{1-\alpha^2-\beta^2}\,i+\alpha j+\beta k,\quad
 x=\big(\sqrt{1-|\eta|^2}+\eta_1i+\eta_2j+\eta_3k\big)x_0 .
\]
For the coordinate differentials take the round tangent projections of $(j,0)$, $(k,0)$, $(0,ix_0)$, $(0,jx_0)$ and $(0,kx_0)$. Use the point $(0,0,z_1,z_2,0)$ and the covector frame
\[
          \xi=(1,0,z_3,z_4,0),\qquad \zeta=(0,z_5,z_6,z_7,1).
\]
These seven variations complement the tangent space of the flat family. Indeed, normalize the columns $\alpha$ and $\eta_3$ of a nearby frame to the identity. The four coordinates held fixed are $\alpha,\beta,\eta_3$ and the $\beta$ entry of the first covector. Two rotations move $p$ freely; rotation about $i$ varies the last entry with derivative one, and motion of $x_0$ with velocity $kx_0$ varies $\eta_3$ alone among these coordinates. This also works for $sc=0$.

Write $s=\tau/\sqrt{D}$, $c=1/\sqrt D$, $D=1+\tau^2$. Let $Q$ be the matrix of $D^2(q_0+rB_{\HH})$ in the coordinate coframe. The scale $D^2$ clears denominators because $x_0$ occurs in pairs with at most four factors. Extend the covectors with constant coordinate entries and put
\[
 U=Q\xi,\quad V=Q\zeta,\quad F=\xi^TQ\xi,\quad G=\zeta^TQ\zeta,
 \quad H=\xi^TQ\zeta,\quad J=[U,V].
\]
For this scaled cometric the closed one-form curvature formula \cite[Theorem~3.4]{MMM} gives
\begin{align}
 4N&=R-3J^TQ^{-1}J,\label{eq:mario}\\
 R&=2\big(U(UG-VH)+V(VF-UH)\big)+|\dd H|_Q^2-\ip{\dd F}{\dd G}_Q .\notag
\end{align}
Equivalently use $2\nabla_UU=\nabla F$, $2\nabla_VV=\nabla G$, $2\nabla_UV=\nabla H+J$. Differentiate in the spatial coordinates \emph{before} evaluating at the chosen point. Total degree four in the spatial variables, tilts and $r$ suffices since at most two derivatives occur. Thus $\sqrt{1-u}$ can be replaced by $1-u/2-u^2/8$ for the quadratic arguments in the chart.

Put $y=(z_1,\ldots,z_7,r)^T$. The constant term of $J$ is zero, since on the original torus the coordinate functions $\alpha,\eta_3$ are sines of angular parameters measured from the center and the metric is constant in those parameters. The constant and linear terms of $R$ vanish by flatness, criticality, and the symmetry taking $r$ to $-r$. Denote the linear term of $J$ by $Ly$, the quadratic term of $R$ by $y^TAy$, and the constant term of $Q$ by $Q_0$. Form the symmetric matrix
\[
 M=\begin{pmatrix}Q_0/3&L\\ L^T&A\end{pmatrix}
\]
and let $M_{12}$ be its leading principal submatrix of size twelve. Completing the square first in the initial five variables gives $A-3L^TQ_0^{-1}L$. Completing it in the seven transverse variables gives the coefficient of $r^2$ in the minimum of $4N$. The two steps together give $\det M/\det M_{12}$. The denominator is positive by Proposition~\ref{prop:flats} and transversality. Since scaling the cometric by $D^2$ multiplies the numerator by $D^6$, \eqref{eq:min} gives
\begin{equation}\label{eq:quadratic}
 K_\nu(\tau^2)=\frac{10^9\det M}{32\Delta_\nu D^6\det M_{12}} .
\end{equation}

For completeness, we describe a finite polynomial identity check. The degrees in $\tau$ of $Q_0,L,A$ are at most $4,8,12$, respectively. Thus the determinants in \eqref{eq:quadratic} have degrees at most $116,104$. Put $w=\tau^2$, $P_\nu(w)=\sum_{j=0}^4 p_jw^j$ and $D_\nu(w)=1+d_1w+d_2w^2$. Solve the seven linear equations
\begin{equation}\label{eq:identity}
 10^9\det M\,D_\nu(\tau^2)=32\Delta_\nu D^4\det M_{12}\,P_\nu(\tau^2)
\end{equation}
at $\tau=0,\ldots,6$. Substitution gives equality at each integer from $-60$ to $60$. Both sides have degree at most $120$, proving the identity. This gives $K_\nu=P_\nu/((1+w)^2D_\nu)$ and $K_\nu(\infty)=p_4/d_2$. The integer parts of the coefficients multiplied by $10^6$ are
\begingroup
\[
 \setlength{\arraycolsep}{3pt}
 \begin{array}{c|rrrrr|rr}
   &p_0&p_1&p_2&p_3&p_4&d_1&d_2\\ \hline
 \mathcal A&5438666&22209447&36254819&26686688&7216667&1682114&669356\\
 \mathcal B&5473085&17254104&34826223&39490128&16450761&2525559&1508904
 \end{array}
\]
\endgroup
With $d_0=1$, the contribution of $p_i d_j$ to $T_\nu$ in Lemma~\ref{lem:orbit-angle} is
\[
       p_i d_j\big((i-j)w^{i+j-1}+(i-j-2)w^{i+j}\big).
\]
Use the intervals with endpoints the tabulated integers and their successors divided by $10^6$. The tests below are affine in each coefficient separately after clearing positive denominators, so it suffices to check the $2^7$ vertices. They give the signs in the lemma and $T_{\mathcal B}(0.287776)<0<T_{\mathcal B}(0.287777)$. Bounding the positive numerator and denominator separately at the endpoints yields $4.68152<K_{\mathcal B}(w_0)<4.68156$ and $0.22346<w_0/(1+w_0)<0.22347$.

\subsection*{AI disclosure}
The authors used publicly available OpenAI's ChatGPT and Google DeepMind's Gemini models within Antigravity to conduct the experiments that led to the results reported in this paper; in particular, the first drafts of proofs were machine-generated. The final write-up of all results, along with this paper's context, was written by the authors, who take full responsibility for the mathematical arguments.

\end{document}